\pdfoutput=1
\documentclass[11pt]{amsart}
\usepackage[T1]{fontenc}
\usepackage{lmodern}
\usepackage[margin=1.15in]{geometry}
\usepackage{amsmath,amssymb,amsthm,mathtools}
\usepackage{enumitem}
\usepackage{xcolor}
\usepackage{graphicx}
\usepackage{microtype}
\usepackage[sort,nocompress]{cite}
\usepackage[colorlinks=true,linkcolor=blue!60!black,citecolor=blue!60!black,urlcolor=blue!60!black]{hyperref}

\newtheorem{theorem}{Theorem}[section]
\newtheorem{proposition}[theorem]{Proposition}
\newtheorem{lemma}[theorem]{Lemma}
\newtheorem{corollary}[theorem]{Corollary}
\theoremstyle{definition}
\newtheorem{definition}[theorem]{Definition}
\theoremstyle{remark}
\newtheorem{remark}[theorem]{Remark}
\numberwithin{equation}{section}

\newcommand{\R}{\mathbb{R}}
\newcommand{\B}{S}
\newcommand{\dd}{\,\mathrm{d}}
\newcommand{\Mb}{m_{\partial}}
\newcommand{\Mi}{m_{\mathrm i}}
\newcommand{\Ob}{\overline{\Omega}}
\newcommand{\newpar}{\par\addvspace{\bigskipamount}\noindent}
\makeatletter
\renewcommand{\paragraph}{\@startsection{paragraph}{4}%
 \z@{.5\linespacing\@plus.7\linespacing}{-.5em}{\normalfont\bfseries}}
\makeatother
\DeclareMathOperator{\supp}{supp}

\hypersetup{pdfauthor={Dirk Horstmann},pdftitle={Positive residual mass and critical global existence for the two-dimensional Neumann Keller--Segel system}}
\date{January 3, 2027}
\begin{document}
\title[Positive residual mass and critical global existence]{Positive residual mass and critical global existence for the two-dimensional Neumann Keller--Segel system}
\author{Dirk Horstmann}
\address{Universit\"at zu K\"oln, Weyertal 86--90, 50931 K\"oln, Germany}
\email{dhorst@math.uni-koeln.de}
\begin{abstract}
The present paper studies the two-dimensional Keller--Segel system
\[
 u_t=\nabla\cdot(\nabla u-u\nabla v),\qquad
 \varepsilon v_t=\Delta v-\varrho v+u,\qquad
 \partial_\nu u=\partial_\nu v=0 
\]
on a smooth bounded connected domain, where $u$ denotes the cell density, $v$ the signal concentration, $\varepsilon\ge0$ the relaxation parameter, $\varrho>0$ the degradation rate and $\nu$ the outward unit normal. It is shown that at a finite blow-up time the density possesses a positive lower bound near every point of the closed domain where it stays locally bounded. The proof is based on a local estimate for the signal gradient and a parabolic Harnack inequality up to the boundary. Thus, we show that at a finite blow-up time not all mass can concentrate completely in isolated blow-up points. To be precise we prove that, if the blow-up set is finite, a positive amount of mass remains outside of it. So our result makes the known mass count strict and excludes finite-time blow-up at the precise critical mass $4\pi$ on every smooth bounded connected domain. On the disc the corresponding endpoint for the mass that leads to global existence is $8\pi$ for data invariant under a rotation of finite order greater than one (including radially symmetric initial data). For the full parabolic--parabolic system the counting argument requires a lower bound for the free energy, which holds in these two endpoint cases for the critical masses. Furthermore, we treat the full parabolic--parabolic system without degradation by subtracting the mean of the signal. For the parabolic--elliptic system corresponding results are already known: H.~Ohtsuka, T.~Senba and T.~Suzuki (2007) proved the strict mass count and the global existence at mass $4\pi$ for the Neumann problem, and T.~Suzuki (2013) treated a Dirichlet condition for the signal. However, according to our knowledge the results of the present paper for the full parabolic--parabolic system are new.
\end{abstract}
\maketitle

\section{Introduction and results}\label{sec:intro}

Let $\Omega\subset\R^2$ be a smooth bounded connected domain. For $x\in\Omega$ and $t>0$ let $u(x,t)$ denote the cell density of a positive chemotactic motile species and $v(x,t)$ the corresponding chemotactic signal concentration, which satisfy the two-dimensional Keller--Segel system \begin{equation}\label{eq:KS}
 u_t=\nabla\cdot(\nabla u-u\nabla v),\qquad
 \varepsilon v_t=\Delta v-\varrho v+u,\qquad
 \partial_\nu u=\partial_\nu v=0 .
\end{equation}
The equations hold in $\Omega$ and the no-flux Neumann boundary conditions on $\partial\Omega$, where we use the notation $\partial_\nu=\nu\cdot\nabla$ for the outward unit normal $\nu$. Unless it is stated otherwise in the text we use a degradation rate $\varrho>0$. For the relaxation parameter $\varepsilon=0$ the signal is determined by the density at each time, while for $\varepsilon>0$ it evolves from its own initial value. Since in the case of an elliptic equation for the chemotactic signal without degradation an integration of the equation would lead to $0=\int_\Omega u$, we, therefore, consider for positive mass in this situation the separate equation $-\Delta w=u-\bar u$, $\partial_\nu w=0$, $\bar w=0$, where $\bar z=|\Omega|^{-1}\int_\Omega z\dd x$ denotes a spatial mean and $|\Omega|$ the area of $\Omega$.
\newpar
It is known that an isolated finite-time blow-up point carries at least $8\pi$ units of mass in the interior and at least $4\pi$ on a smooth Neumann boundary \cite{NSS00,SS01}. At a critical mass these known lower bounds lead to a question that still has not been completely answered. To be precise, one might ask whether all cells resp. all mass can collect at the blow-up points or not. For the parabolic--elliptic system this question has been answered with ``No'' by H.~Ohtsuka, T.~Senba and T.~Suzuki \cite[Theorem~4]{OSS07} for the Neumann problem and by T.~Suzuki \cite{Suz13} for the Dirichlet boundary condition $v=0$ on $\partial\Omega$. In the present paper we study this question for the full parabolic--parabolic system with Neumann boundary conditions, where blow-up at a boundary point is possible. Our approach also covers the parabolic--elliptic system, so that we can treat an elliptic or alternatively a parabolic equation for the chemotactic signal at the same time. We approach this question from a regular point, where the control of the signal gradient allows us to follow a positive amount of cell mass right up to the blow-up time.
\newpar
So let us write $\Mb=4\pi$ and $\Mi=8\pi$ for these mass thresholds.
Throughout this paper an integral without an indicated domain is meant to be an integral over $\Omega$ with respect
to planar Lebesgue measure $\dd x$, and we use the notation $\|z\|_p$ for the
$L^p(\Omega)$ norm unless another domain is specified.
\newpar
At first, let us make the following assumption on the initial data.
\newpar
\noindent\textbf{(A)} The initial density $u_0\in C^\infty(\Ob)$ is nonnegative and nonzero, with mass $\lambda=\int_\Omega u_0$. For $\varepsilon>0$ we also assume that $v_0\in C^\infty(\Ob)$ is nonnegative. All conditions on $v_0$ therefore refer to the case $\varepsilon>0$.
\newpar
With the change of variables $u(x,t)=\varrho\,u^*(\sqrt\varrho\,x,\varrho t)$, $v(x,t)=v^*(\sqrt\varrho\,x,\varrho t)$ all results stated for unit degradation can also be applied at any fixed $\varrho>0$, since $(u^*,v^*)$ solves \eqref{eq:KS} with $\varrho=1$ and the same $\varepsilon$ on the domain $\sqrt\varrho\,\Omega$, and the mass does not change. Under our general assumption (A), system \eqref{eq:KS} has a unique solution on a maximal time-interval $[0,T_{\max})$. This solution is classical for $0<t<T_{\max}$ and attains its initial data continuously. To ensure classical regularity up to $t=0$ one also has to assume the usual Neumann compatibility conditions for the initial data. For $t>0$ the density is positive on $\Ob$ and we set $u(t)=u(\cdot,t)$. Integrating the cell equation over $\Omega$ gives $\frac{\dd}{\dd t}\int_\Omega u(t)=\int_{\partial\Omega}(\partial_\nu u-u\partial_\nu v)=0$, so $\int_\Omega u(t)=\lambda$. If $T_{\max}<\infty$, then $\limsup_{t\uparrow T_{\max}}\|u(t)\|_{L^\infty(\Omega)}=\infty$ \cite{Bi98}, \cite[Section~2]{NSS00}. For $\varepsilon>0$ the signal $v$ has to become unbounded in this case, too: If $\Omega$ is simply connected, then $u$ and $v$ have at least one common blow-up point \cite[Proposition~2]{Hor01Nonsym}. Furthermore, on every smooth bounded domain $\int_\Omega e^{av(t)}\dd x$ tends to infinity as $t\uparrow T_{\max}$ for all $a>1$ \cite{SS00} (see also \cite[p.~354]{SS01b}). In accordance with the standard convention that we set $0\log0=0$, the system has the following free energy
\begin{equation}\label{eq:W}
 \mathcal H_{\varrho}(u,v)=\int_\Omega u\log u-\int_\Omega uv+
 \frac12\int_\Omega (|\nabla v|^2+\varrho v^2)
\end{equation}
that was introduced independently in \cite{Bi98}, \cite{GZ98} and \cite{NSY97} (see \cite[p.~350]{SS01b}). In \cite{Hor01Lyap} a sufficient condition for the existence of Lyapunov functionals for various chemotaxis systems of Keller--Segel type is given. Differentiating \eqref{eq:W} with respect to time gives us the dissipation of the free energy along a classical solution. So the following equation holds for classical solutions:
\begin{equation}\label{eq:W-dissipation}
 \frac{\dd}{\dd t}\mathcal H_{\varrho}(u,v)
 =-\int_\Omega u|\nabla(\log u-v)|^2-\varepsilon\int_\Omega v_t^2.
\end{equation}
For $t>0$ the positivity of the cell density $u$ allows us to set $Q=\log u-v$.
Differentiating the energy and integrating the signal gradient by parts, we see that the boundary terms vanish by the two Neumann conditions, and that $\int u_t=0$ holds, i.e. the mass is conserved. Here and in the following a prime denotes the derivative with respect to $t$ for functions which only depend on $t$. Thus
\[
 \mathcal H_{\varrho}'=\int Q\,u_t+\int(-\Delta v+\varrho v-u)v_t
 =\int Q\nabla\cdot(u\nabla Q)-\varepsilon\int v_t^2 ,
\]
which gives \eqref{eq:W-dissipation} after one more integration by
parts. We will abbreviate $\mathcal H_{\varrho}(u(t),v(t))$ to
$\mathcal H_{\varrho}(t)$.
\newpar
For an elliptic equation for the chemotactic signal with positive degradation, let $\Delta_N$ denote the Laplacian with homogeneous Neumann boundary condition. Its resolvent $G_{\varrho}=(-\Delta_N+\varrho)^{-1}$ sends a source $g$ to the unique solution of $-\Delta z+\varrho z=g$,
$\partial_\nu z=0$. Thus, in this setting, the signal is explicitly given by $v(t)=G_{\varrho}u(t)$.
Testing the signal equation in this setting by $v$ gives $\int(|\nabla v|^2+\varrho v^2)=\int uv$. The full energy in the parabolic--elliptic setting is therefore the reduced energy
$\mathcal F_{\varrho}(u)=\int_\Omega u\log u-\tfrac12\int_\Omega uG_{\varrho}u$.
A variational formulation of the stationary problem without a symmetry assumption is given in \cite[Section~5]{Hor01Nonsym}.
\newpar
Before we state our results, let us briefly recall some of the known results from the literature (where we do not claim completeness of this brief summary). For $\lambda<\Mb$ solutions exist globally in time \cite{Bi98,GZ98,NSY97} and remain bounded \cite{NSY97}. For radially symmetric initial data on a disc the corresponding range is $\lambda<\Mi$ \cite{NSY97}, and Senba and Suzuki \cite{SS00} showed the global existence in this range also for initial data which are invariant under $x\mapsto-x$ (see also \cite[p.~1256]{HNSS01}). For an elliptic equation for the chemotactic signal the solutions also exist globally in time for $\lambda=\Mb$ \cite[Theorem~2]{OSS07}. For $\lambda>\Mi$ Herrero and Vel\'azquez \cite{HV97} constructed radially symmetric solutions in the disc that blow up at the origin in finite time. According to \cite[p.~3325]{Mi16} Mizoguchi and Winkler showed in \cite{MWa} for the full parabolic--parabolic system that finite-time blow-up occurs for a large class of radially symmetric initial data. (To our knowledge \cite{MWa} is unpublished. Therefore we cite this result as it is stated in \cite{Mi16}.) Recently Fuest, Lankeit and Mizukami \cite[Theorem~7.1]{FLM26} gave a simplified proof for $\varepsilon=1$, which shows that for every $\lambda>\Mi$ there are radially symmetric initial data for which the solution blows up in finite time. For $\lambda>\Mb$ with $\lambda/\Mb\notin\{1,2,\dots\}$, Horstmann and Wang \cite{HW01} constructed initial data on simply connected domains for which the solution becomes unbounded in finite or infinite time. For the system without degradation on a disc the same has been shown in \cite{Hor02} with radially symmetric initial data for $\lambda>\Mi$ with $\lambda/\Mi\notin\{1,2,\dots\}$.

\begin{definition}
Let $T:=T_{\max}<\infty$. In the following definition the sequences
satisfy $x_k\in\Ob$ and $0<t_k<T$. For a cell density $u(x,t)$ that solves the first equation of the considered Keller--Segel system the \emph{blow-up set} is defined by
\[
\B:=\{x\in\Ob:\ \text{there are } x_k\to x,\ t_k\uparrow T \text{ with } u(x_k,t_k)\to\infty\}.
\]
A point of $\Ob\setminus\B$ is called \emph{regular}: its relative
neighbourhood in $\Ob$ can be chosen so that $u$ stays bounded there
up to time $T$. A point $x_0\in\B$ is \emph{isolated} if there is $R>0$ such that $u$ is uniformly bounded on $(\Omega\cap\{r<|x-x_0|<R\})\times[0,T)$ for every $0<r<R$.
\end{definition}
Let us first remark that $\B$ is closed and not empty. To see that $\B$ is
closed, let $q_j\in\B$ with $q_j\to q$. By the definition of $\B$ we find for
each $j$ a point $x_j\in\Ob$ with $|x_j-q_j|<1/j$ and a time $t_j\in(T-1/j,T)$
with $u(x_j,t_j)>j$, where we can choose the times $t_j$ one after the other
such that they are increasing. Thus we get $x_j\to q$, $t_j\uparrow T$ and
$u(x_j,t_j)\to\infty$, i.e. $q\in\B$. Furthermore, since $T<\infty$, there are
times $s_k\uparrow T$ with $\|u(s_k)\|_{L^\infty(\Omega)}\to\infty$. Let
$y_k\in\Ob$ be a point at which $u(\cdot,s_k)$ attains its maximum. Since $\Ob$
is compact, a subsequence of the $y_k$ converges to a point of $\Ob$, and this
point belongs to $\B$. Therefore $\B$ is not empty.

\subsection{Main results} 
Let us use the notations $B_R(q)=\{x\in\R^2:|x-q|<R\}$ and the abbreviation $B_R=B_R(0)$ for $q=0$.
For each time $t<T$ we identify the density $u(t)$ with the measure
$u(t)\dd x$ on the compact set $\Ob$. Since $\partial\Omega$ has Lebesgue
measure zero, none of these measures has mass on the boundary. We say that
$u(t_j)\dd x$ converges weakly-$*$ to a measure $\mu$ on $\Ob$ along a
sequence $t_j\uparrow T$ if
\[
\int_\Omega\psi\,u(t_j)\dd x\to\int_{\Ob}\psi\dd\mu
\quad\text{for every }\psi\in C(\Ob).
\]
The limit measure $\mu$ can have positive mass on $\partial\Omega$, since
the mass of $u(t_j)$ can concentrate near the boundary as $t_j\uparrow T$.
For $q\in\Ob$ we denote by $\delta_q$ the Dirac measure at $q$, i.e.
$\int_{\Ob}\psi\dd\delta_q=\psi(q)$ for every $\psi\in C(\Ob)$. Here $q$ may
also be a boundary point.
\newpar
Let us remark that the positivity estimate in the following theorem is local. It
needs only the conservation of mass and the boundedness of $u$ near the considered
point $x_0$. Therefore it holds for $\varepsilon=0$ as well as for $\varepsilon>0$
without any assumption on the free energy. However, to get a positive amount of mass
outside of the blow-up set we need at least one regular point, i.e. $\B\ne\Ob$. For
$\varepsilon=0$ this is always true, since the blow-up set is finite (see
Proposition~\ref{prop:NSS}(b)). For $\varepsilon>0$ the finiteness of $\B$ is only
known under additional assumptions, for example if the free energy is bounded from
below or if the initial data on the disc are radially symmetric (see
Proposition~\ref{prop:NSS}(b) and~(c)). Thus Corollary~\ref{cor:strict} holds without
further assumptions for $\varepsilon=0$, whereas for $\varepsilon>0$ we assume a lower
bound for the free energy.
\begin{theorem}[Positivity outside the blow-up set]\label{thm:main}
Let us assume (A) and let $T=T_{\max}<\infty$. Furthermore, we suppose that $\B\ne\Ob$. For every $x_0\in\Ob\setminus\B$ there are $R>0$ and $c>0$ such that
\[
u\ge c\quad\text{in }\big(\Omega\cap B_R(x_0)\big)\times(T-R^2,T).
\]
Thus every weak-$*$ limit $\mu$ of $u(t)\dd x$ along a sequence $t\uparrow T$ satisfies $\mu(\B)<\lambda$.
\end{theorem}

The proof of this theorem will combine the local boundedness of $u$ away from $\B$ with the gradient estimate for $v$ from \cite{NSS00} and a parabolic Harnack inequality up to the Neumann boundary. At a blow-up point the nondegeneracy theorem of Mizoguchi and Souplet for the full parabolic--parabolic system gives a complementary estimate \cite[Theorem~1.1]{MS14}: in a neighbourhood of such a point the cell density $u$ cannot stay below $c_0/(T-t)$ for all times sufficiently close to $T$ if $c_0>0$ is small. For $\varepsilon=\varrho=1$ Heihoff and Winkler \cite[Theorem~1.3 and Corollary~1.4]{HeW26} estimate the growth of the local entropy and of local $L^q$ norms near a blow-up point. Together with the established blow-up analysis of \cite{NSS00,SS01} the positivity estimate thus makes the classical mass bound strict.

\begin{corollary}[Strict mass inequality]\label{cor:strict}
Let us assume (A) and $T_{\max}<\infty$. Furthermore, we suppose that either $\varepsilon=0$, or $\varepsilon>0$ and $\inf_{0\le t<T_{\max}}\mathcal H_{\varrho}(t)>-\infty$. Then $\B$ is finite and
\[
u(t)\dd x\rightharpoonup\mu=\sum_{q\in\B}m(q)\delta_q+f\dd x\quad\text{as }t\uparrow T_{\max}
\]
weakly as measures on $\Ob$ along every sequence of times approaching $T_{\max}$ from below. Here the notation $m(q)$ is used for $\mu(\{q\})$.
\newpar
The residual density $f\in L^1(\Omega)$ has the continuous representative
\[
f(x)=\lim_{t\uparrow T_{\max}}u(x,t)\text{ on }\Ob\setminus\B.
\]
We have $f\not\equiv0$, $m(q)\ge\Mi$ for $q\in\Omega$, and $m(q)\ge\Mb$ for $q\in\partial\Omega$.
Furthermore,
\[
\sum_{q\in\B}m(q)<\lambda.
\]
Writing $\#E$ for the number of points of a finite set $E$, we get
\[
\Mi\,\#(\B\cap\Omega)+\Mb\,\#(\B\cap\partial\Omega)<\lambda .
\]
\end{corollary}

\begin{figure}[!t]
\centering
\includegraphics[width=\textwidth]{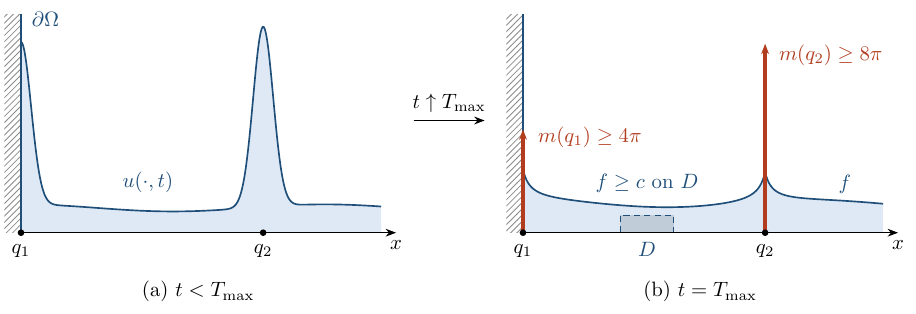}
\caption{Schematic illustration of Corollary~\ref{cor:strict} along a curve through a boundary blow-up point $q_1$ and an interior blow-up point $q_2$. (a) The density shortly before the blow-up time. (b) The limiting measure consists of the point masses $m(q_1)\ge4\pi$ and $m(q_2)\ge8\pi$ (arrows) and the residual density $f$. On a ball $D$ away from $\B$ we have $f\ge c>0$. Thus at least the mass $c|D|$ remains outside of the blow-up set, and we get $m(q_1)+m(q_2)<\lambda$.}
\label{fig:mass}
\end{figure}

The decomposition of the limiting measure and the strict mass inequality are illustrated in Figure~\ref{fig:mass}. For $\varepsilon=0$ the strict inequality for the number of blow-up points is due to Ohtsuka, Senba and Suzuki \cite[Theorem~4]{OSS07}. We include this case, since our proof is the same for both signal equations.

\begin{corollary}[Number and symmetry of singular points]\label{cor:orbitbudget}
Under the hypotheses of Corollary~\ref{cor:strict}, let $N_i$ and $N_b$ be the numbers of interior and boundary blow-up points. Writing $\lceil s\rceil$ for the smallest integer at least $s$, we have
\[
2N_i+N_b\le\left\lceil\frac{\lambda}{\Mb}\right\rceil-1.
\]
Thus, if $\Mb<\lambda\le\Mi$, any finite-time blow-up occurs at a single boundary point. Furthermore, the limiting density $f$ has a positive lower bound on every compact subset of $\Ob\setminus\B$.
\newpar
Let $\mathsf G$ be a finite group of Euclidean isometries preserving $\Omega$ and the initial data. The orbit of $x$ is $\mathsf Gx=\{gx:g\in \mathsf G\}$. We define the smallest mass required by such an orbit by
\[
\lambda_{\mathsf G}=\min_{x\in\Ob}
\begin{cases}
\Mi\,\#(\mathsf Gx),&x\in\Omega,\\
\Mb\,\#(\mathsf Gx),&x\in\partial\Omega.
\end{cases}
\]
Then finite-time blow-up requires $\lambda_{\mathsf G}<\lambda$ under the hypotheses of Corollary~\ref{cor:strict}. Thus we have $T_{\max}=\infty$ for $\lambda\le \lambda_{\mathsf G}$, if these hypotheses are satisfied at a finite maximal time.
\end{corollary}

For $\Mb<\lambda<\Mi$ the result is already a consequence of \cite[Theorems~1 and~2]{NSS00}, and the strict inequality adds the endpoint $\lambda=\Mi$ (for $\varepsilon=0$ this endpoint is contained in \cite[Theorem~4]{OSS07}). Of course, for the full parabolic--parabolic system one has to verify in addition the lower energy bound in Corollary~\ref{cor:strict}.
\newpar
On the unit disc $B=B_1(0)$ we write $R_\theta$ for the counterclockwise rotation about the origin through the angle $\theta$. The group generated by $R_{2\pi/n}$, $n\ge2$, has $\lambda_{\mathsf G}=\Mi$, since the origin is fixed and every noncentral orbit consists of $n$ points. Thus the symmetry constraint excludes the single boundary point which is allowed by the counting bound at mass $\Mi$.
\newpar
\emph{Data which are invariant under a half-turn.}
Let us suppose that the hypotheses of Corollary~\ref{cor:strict} hold on the unit disc, that the initial data are invariant under $x\mapsto-x$ and that $8\pi<\lambda\le16\pi$. We put $c=1$ if $0\in\B$ and $c=0$ otherwise, and let $i$ resp. $b$ be the number of the pairs of opposite interior resp. boundary points in $\B$. Then we have $N_i=c+2i$, $N_b=2b$ and
\[
  1\le c+2i+b<\frac{\lambda}{8\pi}\le 2 .
\]
Thus $\B$ consists either of the center alone or of a single pair of opposite boundary points. Since the inequality is strict, two boundary pairs or the center together with a boundary pair are excluded also for $\lambda=16\pi$. If the data are invariant under a quarter-turn, a single pair is not possible either.

\begin{corollary}[Fourfold symmetry near four boundary masses]\label{cor:fourfold}
Let us suppose that the hypotheses of Corollary~\ref{cor:strict} hold, $\Omega=B$ is the unit disc, and the initial data are invariant under the quarter-turn $R=R_{\pi/2}$. If $4\Mb<\lambda\le6\Mb$, then
\[
\B=\{0\}\quad\text{or}\quad
\B=\{p,Rp,R^2p,R^3p\}
\quad\text{for some }p\in\partial B.
\]
At $\lambda=4\Mb$, the blow-up set is $\{0\}$.
\newpar
For $4\Mb<\lambda\le6\Mb$, the blow-up set consists of four boundary points if $0\notin\B$. A sufficient condition for this is given by
\begin{equation}\label{eq:centre-exclusion}
\limsup_{t\uparrow T_{\max}}\int_{B_r(0)}u(x,t)\dd x<\Mi
\quad\text{for some }r\in(0,1).
\end{equation}
In this case all four blow-up points carry the same mass $m$. Let $\lambda=4\Mb+\delta$ and let $\lambda_f=\int_B f\dd x$ be the mass remaining away from the four points. Then
\begin{equation}\label{eq:fourfold-mass}
\mu=m\sum_{j=0}^3\delta_{R^jp}+f\dd x,
\qquad 4m+\lambda_f=4\Mb+\delta,
\end{equation}
where
\begin{equation}\label{eq:fourfold-bounds}
\Mb\le m<\Mb+\frac{\delta}{4},\qquad 0<\lambda_f\le\delta.
\end{equation}
For an elliptic signal with positive degradation
($\varepsilon=0$, $\varrho>0$), these masses are given by
\begin{equation}\label{eq:fourfold-exact}
 m=4\pi,\qquad \lambda_f=\lambda-16\pi=\delta .
\end{equation}
\end{corollary}
\newpar
\emph{Remarks on Corollary~\ref{cor:fourfold}.} Under a quarter-turn every orbit away from the center consists of four points, whereas under a half-turn symmetry, resp. under symmetry with respect to both coordinate reflections, two-point orbits are possible. For $\varepsilon>0$ the lower energy bound in Corollary~\ref{cor:strict} remains a separate hypothesis. Condition \eqref{eq:centre-exclusion} bounds the mass near the center as time approaches blow-up.
\newpar
The parabolic--elliptic system with $\varrho>0$ indeed possesses solutions with four boundary blow-up points. Let $e_1=(1,0)$ and $e_2=(0,1)$. For every $\lambda>16\pi$ and every prescribed initial energy the construction in \cite[Theorem~4.2]{A26} with $n=4$ gives smooth initial data which are invariant under the symmetries of the square, and the corresponding solution blows up in finite time exactly at $\{\pm e_1,\pm e_2\}$. By \eqref{eq:fourfold-exact} the regular part then has the mass $\pi$ for $\lambda=17\pi$ and $8\pi$ for $\lambda=24\pi$.
\newpar
Now let us consider a sequence of four-point solutions with total masses $4\Mb+\delta_k$, where $\delta_k\downarrow0$. For the $k$th solution let $\mu_k$ be its limiting measure at blow-up. We choose one boundary point $p_k$ of its orbit and denote the common atomic mass and the residual density by $m_k$ and $f_k$. By compactness of $\partial B$ and \eqref{eq:fourfold-bounds}, a subsequence satisfies
\[
p_k\to p,\qquad m_k\to\Mb,\qquad \|f_k\|_1\to0,
\qquad
\mu_k\rightharpoonup\Mb\sum_{j=0}^3\delta_{R^jp}.
\]
To see this, let us first choose a subsequence with $p_k\to p\in\partial B$, which is possible since $\partial B$ is compact. For the $k$th solution \eqref{eq:fourfold-bounds} gives $\Mb\le m_k<\Mb+\delta_k/4$ and $0<\|f_k\|_1\le\delta_k$. Since $\delta_k\downarrow0$, we get $m_k\to\Mb$ and $\|f_k\|_1\to0$. Now let $\psi\in C(\overline B)$ be a test function. By \eqref{eq:fourfold-mass} we have
\[
\int_{\overline B}\psi\dd\mu_k=m_k\sum_{j=0}^3\psi(R^jp_k)+\int_B\psi f_k\dd x .
\]
Since $\psi$ is continuous, $\psi(R^jp_k)$ tends to $\psi(R^jp)$ for each $j$, and thus the first term converges to $\Mb\sum_{j=0}^3\psi(R^jp)$. The second term tends to zero, since its absolute value is at most $\|\psi\|_\infty\|f_k\|_1\le\delta_k\|\psi\|_\infty$. This proves the weak convergence of $\mu_k$. Thus in the limit the residual density vanishes, and each of the four boundary points carries exactly the mass $\Mb$.
\begin{corollary}[Global existence at critical masses]\label{cor:global}
Let us assume (A). In each of the following cases, the maximal existence time of the solution to \eqref{eq:KS} is infinite:
\begin{enumerate}[label=(\roman*)]
\item $\lambda=\Mb$ on a smooth bounded connected domain $\Omega$.
\item $\Omega=B$ is the unit disc, $u_0,v_0$ are radial, and $\lambda=\Mi$.
\item $\Omega=B$, $u_0(-x)=u_0(x)$ and $v_0(-x)=v_0(x)$, and $\lambda=\Mi$.
\item $\Omega=B$, $u_0,v_0$ are invariant under the rotation $R_{2\pi/n}$ for some $n\ge3$, and $\lambda=\Mi$.
\end{enumerate}
\end{corollary}

\begin{figure}[!t]
\centering
\includegraphics[width=\textwidth]{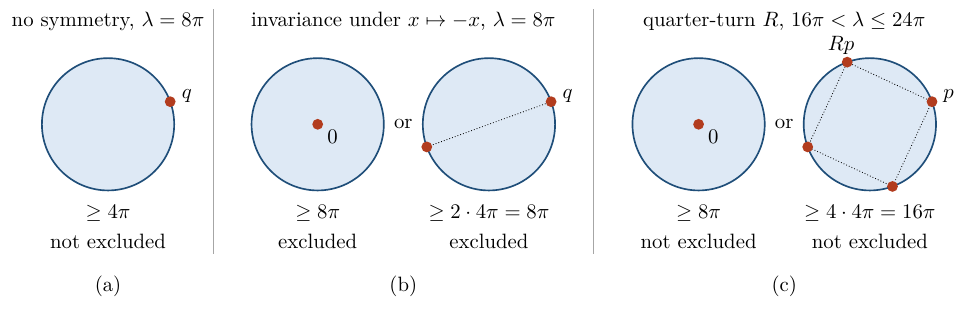}
\caption{Possible blow-up sets on the unit disc under the hypotheses of Corollary~\ref{cor:strict}. Below each disc we give the smallest mass which is required by the marked points. Since a positive amount of mass remains outside of $\B$, this value has to be smaller than $\lambda$. (a) Without symmetry a single boundary point is not excluded at $\lambda=8\pi$. (b) For data which are invariant under $x\mapsto-x$ the center as well as a pair of opposite boundary points would require the whole mass $8\pi$, and a pair of opposite interior points at least $16\pi$. Thus there is no finite-time blow-up (see Corollary~\ref{cor:global}(iii)). (c) The two alternatives of Corollary~\ref{cor:fourfold} for data which are invariant under the quarter-turn $R$.}
\label{fig:symmetry}
\end{figure}

For $\varepsilon=0$ the case (i) is contained in \cite[Theorem~2]{OSS07}, and the cases (ii)--(iv) can be deduced from \cite[Theorem~4]{OSS07} if one counts the points of the orbits. For the full parabolic--parabolic system the corollary is, according to our knowledge, new.
\newpar
Figure~\ref{fig:symmetry} shows the role of the symmetry in Corollaries~\ref{cor:orbitbudget}--\ref{cor:global}.

\subsection{Relation to previous work}

\emph{Comparison with the known results.} Let us first summarize in which points the results of the present paper are, according to our knowledge, new and in which they coincide with results already established in literature. The main new achievement of the present paper is that we make the mass count strict for the full parabolic--parabolic system. Of course the literature on this topic is very large, and thus we cannot exclude that we might have overlooked a contribution, but as far as we know this result is new.

\begin{enumerate}[label=(\alph*)]
\item \emph{The residual density.} For the homogeneous Neumann boundary value problem the decomposition of $u(t)\dd x$ at $T_{\max}$ into point masses of at least $\Mi$ (interior), resp. $\Mb$ (boundary), and a residual density function $f$ is well-known and due to Nagai, Senba and Suzuki \cite[Theorems~1--3]{NSS00}, \cite[Theorems~2 and~3]{SS01} (compare also \cite[Theorem~1]{Na01b}). There $f$ is shown to be nonnegative. Also in later papers the decomposition is stated in this form (see for example \cite[(8.1)]{CS26}, \cite[(14)]{OSS07}), while for the system with an elliptic signal equation it is known that $f$ does not vanish identically. For the Neumann problem this is contained in the proof of \cite[Theorem~4]{OSS07}. There it is stated that the solution stays smooth outside the blow-up set up to the time $T_{\max}$, and if $f$ were equal to zero, then $u$ would vanish everywhere by a unique continuation argument. For the parabolic--elliptic system with $v=0$ on $\partial\Omega$ Suzuki \cite[Theorem~2 and p.~357]{Suz13} proved in a similar way (using the strong maximum principle) that $f$ is positive outside the blow-up set. For radially symmetric solutions on the whole plane see also \cite[Lemma~2.1]{Mi22} and the results therein. Our Theorem~\ref{thm:main} now gives the corresponding result for the full parabolic--parabolic system with homogeneous Neumann boundary conditions, also at regular boundary points. Furthermore, for both types of the signal equation it gives a lower bound for $u$ in a whole neighbourhood of a regular point up to the time $T_{\max}$. Thus the inequalities for the masses and for the number of blow-up points are strict also for $\varepsilon>0$, if the free energy is bounded from below. Of course this is only a statement about finite blow-up times of the corresponding solutions. If the solution concentrates as $t\to\infty$, then the residual density can vanish (see \cite[Theorem~8.2]{CS26}, \cite[Theorem~2]{OSS07}, \cite[Theorem~7]{Suz13}, \cite[Theorem~2]{Suz15b}, and \cite[Theorem~1.5]{Soga25} for a related system with indirect signal production). (In \cite{Suz15b} this is called residual vanishing. In \cite[Theorem~2]{Suz15} the same term is used for a different statement, which is concerned with the mass between the collapses in balls with a radius of order $(T_{\max}-t)^{1/2}$ around an interior blow-up point.)
\item \emph{The critical mass $4\pi$.} For the parabolic--elliptic Keller--Segel model with no-flux boundary conditions for the cell density equation and homogeneous Dirichlet boundary conditions for the chemotactic signal equation there is no blow-up at the boundary. Thus, as a direct consequence, the critical mass is $8\pi$ on every smooth bounded domain. The global existence result at this mass is due to Suzuki \cite[Theorem~7]{Suz13}. (For this conclusion only the lower bound $8\pi$ for the point masses is needed. Their exact values are discussed again in \cite{Suz15a}.) However, for the homogeneous Neumann boundary value problem the critical mass is $4\pi$. For masses satisfying $\Mb\le\lambda<\Mi$ it was known that a solution which blows up in finite time concentrates at the boundary (compare \cite[p.~464]{NSS00}, and for the signal $v$ on simply connected domains with $\Mb<\lambda<\Mi$ see also \cite[Theorem~4]{Hor01Nonsym}). For the parabolic--elliptic system Ohtsuka, Senba and Suzuki \cite[Theorems~2 and~4]{OSS07} proved that $T_{\max}=\infty$ has to hold for $\lambda=\Mb$ on every smooth bounded domain, in both cases, i.e. for $\varrho>0$ and for the mean-free chemotactic signal equation (for the mean-free chemotactic signal equation on the disc see also \cite[Theorem~8.2]{CS26}). For the parabolic--parabolic system Harada, Nagai, Senba and Suzuki \cite[p.~1258]{HNSS01} showed for simply connected domains that a finite-time blow-up at this mass could only occur as a collapse to $4\pi\delta_{x_0}$ at one boundary point $x_0$ (compare \cite{NSS00} and \cite[p.~352]{SS01b}). Whether or not such a solution exists is still mentioned as an open question in \cite[Remark~1.3]{DWZ26}. For the Keller--Segel system coupled to the Navier--Stokes equations Kong, Lai and Wei \cite[Remark~1.4]{KLW24} conjectured that the solutions are global also at the critical mass, and they expect that the approach of \cite{NO16} can be adapted at least for the parabolic--elliptic Keller--Segel system. By Corollary~\ref{cor:global}(i) we see that there is no finite-time blow-up for \eqref{eq:KS} with $\lambda=\Mb$. According to our knowledge this result is new for $\varepsilon>0$.
\item \emph{The mass $8\pi$ on the disc.} For radially symmetric initial data the global existence of the solutions was known for the parabolic--elliptic problems with Dirichlet boundary data for the chemotactic signal (see \cite{BKLN06}) and with Neumann boundary data and a mean-free chemotactic signal (see \cite{MLL26}). For the parabolic--elliptic system with Neumann boundary condition the cases (ii)--(iv) of Corollary~\ref{cor:global} can also be deduced from \cite[Theorem~4]{OSS07}, although they are not explicitly mentioned there. The corollary also treats the full parabolic--parabolic system, where one needs (as already mentioned above) in addition the lower bounds for the free energy in Lemma~\ref{lem:W}(b) and~(c). Furthermore, the initial data need not be radially symmetric, since invariance under one rotation of finite order is sufficient.
\item \emph{The method.} As we have seen, the idea that a positive density survives up to a finite blow-up time, and that therefore the blow-up points cannot carry the whole critical mass, is not new. It has been used by Ohtsuka, Senba and Suzuki \cite{OSS07} for the parabolic--elliptic system with Neumann boundary conditions and by Suzuki \cite{Suz13} for the system with Dirichlet boundary data for the chemotactic signal, on the whole plane by Nagai and Ogawa \cite{NO16}, by Lai, Wei and Zhou \cite[Propositions~5.12 and~5.17]{LWZ23} for the system with a fluid and by Hosono \cite[Lemma~4.11]{Ho26}, and by Choi and Seo \cite[Theorem~8.2]{CS26} for the mean-free elliptic chemotactic signal equation with Neumann boundary data. Choi and Seo obtain the lower bound from the comparison principle. For the system \eqref{eq:KS} considered in the present paper one has $u_t=\Delta u-\nabla v\cdot\nabla u+u(u-\varrho v-\varepsilon v_t)$. Here $v$ is not bounded near a blow-up point and $v_t$ has no sign, so this comparison argument cannot be applied directly to our situation. In the present paper the lower bound follows from a local estimate for $\nabla v$ and Harnack's inequality. This argument needs only the boundedness of $u$ near the considered point and the conservation of mass. Furthermore, this argument also works for the full parabolic--parabolic and the parabolic--elliptic settings of our system equipped with homogeneous Neumann boundary data. For $\varepsilon>0$ one has to show in addition that the free energy is bounded from below at the critical masses, since otherwise the finiteness of the blow-up set is not known.
\end{enumerate}
\newpar
\emph{The whole plane.} Recently Hosono \cite{Ho26} proved global existence for the full parabolic--parabolic Cauchy problem in $\R^2$ at mass $8\pi$ for every nonnegative degradation rate, without any symmetry or moment assumptions. His proof combines exterior estimates with \cite[Proposition~3.12]{NO16} to obtain a positive lower bound for $u$ on a small ball far from the concentration region \cite[Lemma~4.11]{Ho26}, so that a positive amount of cell mass stays away from it. For the parabolic--elliptic system on the plane Buseghin and Collot \cite[Theorem~1.1]{BC26} recently determined the long-time behaviour at mass $8\pi$ for all initial data with finite second moment: these solutions concentrate as $t\to\infty$ with a universal rate.
\newpar
\emph{The critical masses on bounded domains.} Du, Wang and Zhang \cite{DWZ26} proved global existence and boundedness for $\lambda<\Mb$ on smooth bounded domains also for the full parabolic--parabolic system coupled to the Navier--Stokes equations. As mentioned above, they point out that the case $\lambda=\Mb$ is still open for the parabolic--parabolic system, even without the fluid. They also announce that this case will be addressed in a forthcoming work. Also Hosono mentions in the introduction of the preprint version arXiv:2602.03768v1 of \cite{Ho26} that no global existence result is known for the full parabolic--parabolic Neumann boundary value problem at the critical mass. (The published version does not contain this remark.) For the system without the fluid Corollary~\ref{cor:global}(i) answers this question as far as global existence is concerned. Whether or not a given solution remains bounded as $t\to\infty$ is left open by our argument. In general this is not true at the mass $4\pi$: On the disc and for small $\varrho\ge0$ there are solutions with $\varepsilon>0$ which concentrate at one boundary point as $t\to\infty$ \cite[Theorem~12.4]{CV26}. For a full parabolic--parabolic system which is coupled to the Navier--Stokes equations by the force $u\nabla v$, global existence and boundedness are stated in the abstract of \cite{Zh25} for all masses up to and including the critical one. This system is different from the one considered here, since in general the fluid does not stay at rest. Thus the system \eqref{eq:KS} is not a special case of it. For the parabolic--elliptic system Ohtsuka, Senba and Suzuki \cite[Theorem~2]{OSS07} showed that a solution of mass $4\pi$ which is unbounded as $t\to\infty$ concentrates along a sequence of times at one boundary point, and that the motion of this point is determined by the tangential derivative of the Robin function. For radially symmetric solutions of the full parabolic--parabolic system on the disc some further results are known. According to \cite[Theorem~A and Remark~1.2]{Mi20} Mizoguchi and Winkler showed in \cite{MWb} for $\lambda>\Mi$ that a radially symmetric solution blows up in finite time if its initial energy is smaller than the energies of all regular radial stationary solutions of the same mass, and in their proof they excluded the blow-up in infinite time. According to \cite[p.~3325]{Mi16} Mizoguchi showed an energy criterion of this kind also in \cite{MiNP} (for another proof see \cite[Theorem~1.1]{Mi20}). (Also \cite{MWb} and \cite{MiNP} seem to be unpublished, and we cite their results as they are stated in \cite{Mi16,Mi20}.) At the critical masses the situation can be different: Winkler \cite[p.~8037]{Wi19} remarks with reference to \cite{KaS09,MWb} that for this type of system the blow-up in infinite time seems to be restricted to solutions at precisely critical mass levels. If the solutions of Corollary~\ref{cor:global} remain bounded, then for $\varepsilon>0$ and $\varrho>0$ they converge to a stationary solution as $t\to\infty$. This follows from a result by Feireisl, Lauren\c{c}ot and Petzeltov\'a \cite[Theorem~1.1]{FLP07}, which is formulated there for the signal with subtracted mean. On the unit disc Wang, Wang and Yang \cite[Theorem~1.3]{WWY19} proved the convergence to the constant equilibrium for data which are invariant under the rotation $R_{2\pi/m}$, provided that $\lambda<64/\pi$ for $m=2$ and $\lambda<\Mi$ for $m\ge3$ (including radial data). They point out that the asymptotic behaviour in the critical case $\lambda=\Mi$ is unknown. For this mass Corollary~\ref{cor:global}(ii)--(iv) gives the global existence, whereas the asymptotic behaviour is not decided by our argument.
\newpar
On a bounded domain an additional difficulty arises at a regular boundary point. After flattening the boundary by a conformal map we can reflect the cell-density equation and apply the same Harnack estimate as in the interior, while the different interior and boundary thresholds enter through the concentration theorem of \cite{NSS00,SS01}.
\newpar
For the parabolic--elliptic system let us suppose that $q$ lies in the relative interior of a straight boundary segment and that $\Omega$ lies on one side of its supporting line. Then Nagai's moment criterion \cite[Theorem~3.2]{Na01} gives finite-time blow-up for mass $\lambda>\Mb$ if the global second moment $\int_\Omega |x-q|^2u_0(x)\dd x$ is sufficiently small. Senba and Suzuki \cite[Theorem~3]{SS01b} used conformal coordinates for the corresponding local criterion at a smooth boundary, and adding a distant subcritical peak allows to prescribe the initial energy \cite[Theorem~7.1]{A26}. For masses with $\Mb<\lambda\le\Mi$ Corollary~\ref{cor:orbitbudget} locates the singularity at a single boundary point. In particular, at mass $\Mi$ the disc admits finite-time blow-up once the symmetry assumption is dropped. For the full parabolic--parabolic system without prescribed symmetry the same count permits one boundary point as long as the energy stays bounded below.
\newpar
\emph{Classical mass counting.} Under the assumptions of Corollary~\ref{cor:strict}, the estimates in \cite[Theorems~1--2]{NSS00}, \cite{SS01} give $2N_i+N_b\le\lambda/\Mb$, and the strict inequality in Corollary~\ref{cor:strict} reduces this integer count by one whenever $\lambda/\Mb$ is an integer (for $\varepsilon=0$ see \cite[Theorem~4]{OSS07}). For a fourfold symmetry this excludes four boundary singularities at mass $4\Mb$ as well as simultaneous blow-up at the center and at four boundary points at mass $6\Mb$.
\newpar
For the parabolic--elliptic system Chen, Li and Wang \cite{CLW25} established the quantization and described the blow-up after rescaling, and Buseghin, D\'avila, del Pino and Musso \cite{BDDM26} constructed solutions blowing up at any prescribed finite set in the whole plane. The construction in \cite[Theorem~4.2]{A26} gives blow-up at four equally spaced boundary points of the disc with prescribed orientation.
\newpar
\emph{The parabolic--elliptic case.} Biler, Karch, Lauren\c{c}ot and Nadzieja \cite{BKLN06} studied radially symmetric solutions on the disc for $u_t=\nabla\cdot(\nabla u-u\nabla v)$ and $-\Delta v=u$, with zero cell flux and $v=0$ on $\partial B$. At mass $8\pi$ they proved global existence of the solutions and the convergence of the cell density measure to $8\pi\delta_0$ as $t\to\infty$. For this problem Kavallaris and Souplet \cite[Theorem~2.1]{KaS09} determined the precise rate. In the time variable used here the density at the center behaves like $8e^{5/2+2\sqrt{2t}}$ as $t\to\infty$ (the rate $e^{\sqrt{2t}}$ stated there refers to the rescaled time $4t$). Corollary~\ref{cor:global}(ii) gives global existence at the corresponding mass for the Neumann problem with positive degradation. Without symmetry Suzuki \cite[Theorem~7]{Suz13} proved the global existence at mass $8\pi$ for a chemotactic signal with homogeneous Dirichlet boundary condition on every smooth bounded domain and described the motion of the concentration point as $t\to\infty$ for domains close to a disc (see also \cite[Theorem~3]{OSS07}). For the mean-free parabolic--elliptic Neumann system on the disc Choi and Seo \cite[Theorem~8.2]{CS26} proved global existence at $4\pi$ and generic growth in infinite time, while at $8\pi$ Mao, Liu and Li \cite[Theorem~1.1]{MLL26} proved global boundedness and exponential convergence to the constant density for radial data. Above $8\pi$ radially symmetric solutions which exist for all times remain bounded \cite[Theorem~1]{OSS07}, and Mao and Wang \cite[Corollary~1.5]{MW26} showed that unstable radially symmetric equilibria separate global bounded radially symmetric solutions from solutions which blow up in finite time, if the initial data are ordered by their cumulative mass. In Remark~\ref{rem:meanfree} we relate the finite-time count to these results.
\newpar
Let us remark that the companion preprints \cite{A26,CV26} are cited in the present paper only for examples and for comparison. The proofs of our results do not depend on them.
\newpar
Let us now turn to the outline of our paper: In Section~\ref{sec:proof} we will prove the positivity of the solutions outside the blow-up set, while Section~\ref{sec:prelim} will recall the concentration estimates at a finite maximal time of existence and keep track of the relaxation coefficient. Then the corollaries are proved in Section~\ref{sec:corollaries}. Section~\ref{sec:remarks} will collect some remarks, in particular on the mean-free formulation and on domains with corners, and, finally, at the end in Section~\ref{sec:coefficients} all statements are transferred to general coefficients.

\section{Proof of Theorem~\ref{thm:main}}\label{sec:proof}

\begin{figure}[!t]
\centering
\includegraphics[width=\textwidth]{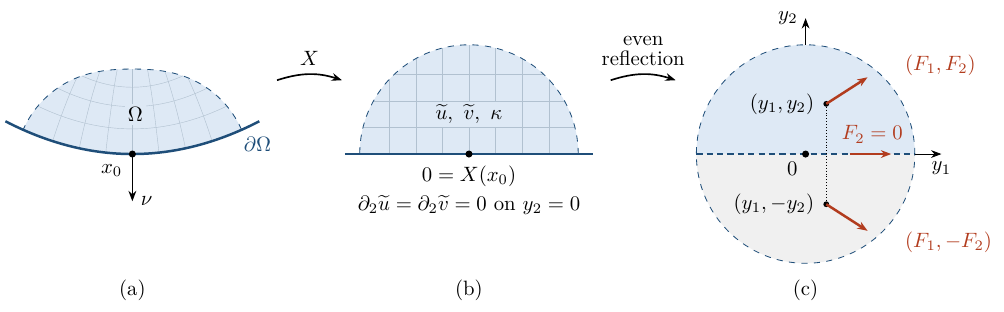}
\caption{Reflection at a regular boundary point $x_0\in\partial\Omega$. (a) The domain near $x_0$. (b) The conformal chart $X$ maps the boundary near $x_0$ into the line $y_2=0$. (c) After the even extension of $\widetilde u$, $\widetilde v$ and $\kappa$ the point $X(x_0)=0$ is an interior point. The arrows indicate the flux $F=(F_1,F_2)$ at two reflected points and on the line $y_2=0$, where $F_2=0$.}
\label{fig:reflection}
\end{figure}

Let us assume $T=T_{\max}<\infty$ and let us fix $x_0\in\Ob\setminus\B$. On every
compact subset $A$ of the relatively open set $\Ob\setminus\B$, the
density is bounded uniformly up to $T$. To see this, let us suppose that $u(x_j,t_j)\to\infty$
with $x_j\in A$. Since the density is bounded on all time intervals ending before $T$, we get
$t_j\to T$. Furthermore, a subsequence of the $x_j$ converges in $A$, and its limit
would belong to $\B$. We choose $0<r<1$ small enough so that $\overline{B_{4r}(x_0)}$
misses $\B$, and we put $L_0=\sup_{(\Omega\cap B_{4r}(x_0))\times(0,T)}u$.
\newpar
\emph{The local drift bound.} Following \cite[proof of Proposition~4.2,
Step~4]{NSS00}, we split $u=u_1+u_2$ with $u_1=u\mathbf1_{B_{2r}(x_0)}$,
where $\mathbf1_E$ is the indicator function of $E$. For $\varepsilon>0$ we set $t_*=T/4$ and $\mathcal P_h=e^{h(\Delta_N-\varrho)}$ for
$h\ge0$. Thus $\mathcal P_hg$ is the solution at time $h$ of the homogeneous
Neumann problem $z_h=\Delta z-\varrho z$, $\partial_\nu z=0$, with initial
value $g$. Dividing the signal equation by $\varepsilon$ we get
$v_t=\varepsilon^{-1}(\Delta_N-\varrho)v+\varepsilon^{-1}u$, and the semigroup generated
by $\varepsilon^{-1}(\Delta_N-\varrho)$ is $\mathcal P_{t/\varepsilon}$. Therefore the
variation-of-constants formula on $[t_*,t]$ gives us
\[
v(t)=\mathcal P_{(t-t_*)/\varepsilon}v(t_*)+\varepsilon^{-1}\int_{t_*}^t\mathcal P_{(t-s)/\varepsilon}u(s)\dd s
\]
and the splitting $u=u_1+u_2$
leads to
\[
 v(t)=\mathcal P_{(t-t_*)/\varepsilon}v(t_*)+v_1(t)+v_2(t),\text{ with }
 v_i(t)=\varepsilon^{-1}\int_{t_*}^t\mathcal P_{(t-s)/\varepsilon}u_i(s)\dd s .
\]
We use the notation $\mathcal P_hg(x)=\int_\Omega p_{\varrho}(x,y,h)g(y)\dd y$. For a spatial
multi-index $\beta$ of order $|\beta|\le2$, this kernel satisfies on $0<h\le T/\varepsilon$ (compare \cite[(10)]{NSS00})
\begin{equation}\label{eq:kernel}
 |D_x^\beta p_{\varrho}(x,y,h)|\le C h^{-(2+|\beta|)/2}
 \exp\big(-|x-y|^2/(Ch)\big),\qquad |\beta|\le2 .
\end{equation}
Let us first consider the term $\mathcal P_{(t-t_*)/\varepsilon}v(t_*)$. For $t\ge T/2$ we
have $h=(t-t_*)/\varepsilon\ge T/(4\varepsilon)$. Since $v(t_*)$ is bounded,
\eqref{eq:kernel} with $|\beta|=1$ gives
\[
 \|\nabla \mathcal P_hv(t_*)\|_\infty
 \le C\|v(t_*)\|_\infty h^{-3/2}\int_{\R^2}e^{-|z|^2/(Ch)}\dd z
 \le C\|v(t_*)\|_\infty h^{-1/2},
\]
and the right-hand side is bounded for these times. Now let us turn to
$v_1$. Since $0\le u_1\le L_0$, in the same way we get
$\|\nabla \mathcal P_hu_1(s)\|_\infty\le CL_0h^{-1/2}$. We put $h=(t-s)/\varepsilon$, i.e.
$\dd s=\varepsilon\dd h$. Thus the factor $1/\varepsilon$ in front of the integral
cancels. Therefore
\[
 \|\nabla v_1(t)\|_\infty
 \le C L_0\int_0^{(t-t_*)/\varepsilon}h^{-1/2}\dd h
 =2C L_0\sqrt{(t-t_*)/\varepsilon}\le 2C L_0\sqrt{T/\varepsilon}.
\]
For $x\in\Omega\cap B_r(x_0)$ the support of $u_2$ is at distance
at least $r$ from $x$. If we use $\|u_2(s)\|_1\le\lambda$ before we integrate
in time, we get
\[
 |\nabla v_2(x,t)|\le C\lambda\int_0^{T/\varepsilon}
 h^{-3/2}e^{-r^2/(Ch)}\dd h\le C\lambda/r .
\]
In the last step we have used that the substitution $z=r^2/(Ch)$ gives
\[
\int_0^{T/\varepsilon}h^{-3/2}e^{-r^2/(Ch)}\dd h
\le (\sqrt C/r)\int_0^\infty z^{-1/2}e^{-z}\dd z.
\]
Both estimates are uniform as $t\uparrow T$.
\newpar
For $\varepsilon=0$ we write $v(t)=G_{\varrho}u(t)$. According to Nagai \cite[(2.9)]{Na01} the Neumann Green kernel of $-\Delta+\varrho$ satisfies the estimate
\[
|\nabla_xG_{\varrho}(x,y)|\le C|x-y|^{-1}.
\]
Let us mention that this can also be seen with help of the heat kernel, since we have $G_{\varrho}(x,y)=\int_0^\infty p_{\varrho}(x,y,h)\dd h$. For $0<h<1$ we use \eqref{eq:kernel} with $|\beta|=1$. Then the calculation above with $r=|x-y|$ shows that this part of the integral contributes at most $C|x-y|^{-1}$ to the gradient. For $h\ge1$ the semigroup property and the factor $e^{-\varrho h}$ give $|\nabla_xp_{\varrho}(x,y,h)|\le Ce^{-\varrho h}$. Thus the contribution of the large times is bounded, and since $\Omega$ is bounded, it is also at most $C|x-y|^{-1}$. Now let $x\in\Omega\cap B_r(x_0)$. The support of $u_1$ lies in $B_{3r}(x)$, and on the support of $u_2$ we have $|x-y|\ge r$. Since $0\le u_1\le L_0$ and $\|u_2\|_1\le\lambda$, the estimate for the Green kernel gives
\[
 |\nabla v(x,t)|\le C\int_\Omega\frac{(u_1+u_2)(y,t)}{|x-y|}\dd y
 \le C L_0\int_{B_{3r}(x)}\frac{\dd y}{|x-y|}+\frac Cr\int_\Omega u_2
 \le 6\pi C L_0r+\frac{C\lambda}r ,
\]
where we have used polar coordinates around $x$ for the integral over $B_{3r}(x)$. (Such a local bound for $\nabla v$ is also used by Senba and Suzuki \cite[p.~43]{SS01}.)
Thus in either case the positive density solves
\begin{equation}\label{eq:udiv}
 u_t=\nabla\cdot(\nabla u-u\mathbf b),\qquad \mathbf b=\nabla v\in
 L^\infty\big((\Omega\cap B_r(x_0))\times(T/2,T)\big) ,
\end{equation}
with zero conormal flux $(\nabla u-u\mathbf b)\cdot\nu$.
\newpar
\emph{Reflection at a regular boundary point.} If $x_0\in\partial\Omega$,
let us choose a boundary-straightening conformal chart $X$ with $X(x_0)=0$,
as in \cite[Section~2]{NSS00}. We write $y=X(x)$, $\widetilde u=u\circ X^{-1}$,
$\widetilde v=v\circ X^{-1}$ and $\kappa=|\det DX|\circ X^{-1}$.
The image lies on the side $y_2>0$. Since the chart is conformal, we have
$DX\,DX^{\mathsf T}=|\det DX|\,\mathrm{Id}$, where $\mathrm{Id}$ denotes the identity matrix in two dimensions. Thus both $\Delta_x u$ and
$\nabla_xu\cdot\nabla_xv+u\Delta_xv$ are multiplied by
$\kappa$ under this change of variables. In the new coordinates our equation becomes
\[
 \widetilde u_t=\kappa\nabla\cdot(\nabla \widetilde u-\widetilde u\nabla\widetilde v)
 =\nabla\cdot F-\nabla\kappa\cdot(\nabla \widetilde u-\widetilde u\nabla\widetilde v),
 \qquad F=\kappa(\nabla \widetilde u-\widetilde u\nabla\widetilde v).
\]
The Neumann boundary conditions give $\partial_2\widetilde u=\partial_2\widetilde v=0$
on $y_2=0$. We extend $\widetilde u$, $\widetilde v$ and $\kappa$ to $y_2<0$ by even
reflection (see Figure~\ref{fig:reflection}), i.e. we put $g(y_1,y_2)=g(y_1,-y_2)$ for $y_2<0$ and
$g\in\{\widetilde u,\widetilde v,\kappa\}$. Since
$\partial_2\widetilde u=\partial_2\widetilde v=0$ on $y_2=0$, the extended
functions $\widetilde u$ and $\widetilde v$ are $C^1$ in space across the
boundary, whereas $\kappa$ is in general only locally Lipschitz. Let
$F=(F_1,F_2)$, i.e. $F_i=\kappa(\partial_i\widetilde u-\widetilde
u\,\partial_i\widetilde v)$ for $i=1,2$. The derivative of an even function
with respect to $y_1$ is again even, and the derivative with respect to
$y_2$ is odd. Therefore $F_1$ is even and $F_2$ is odd in $y_2$, and $F_2=0$ on
$y_2=0$. To check the weak equation, we split a test integral into the upper and
lower half-balls and reflect the lower integral back to the upper
half-ball. The flux boundary terms vanish, since $F_2=0$ on $y_2=0$. Thus the
extended density satisfies on a full cylinder (using the standard convention that repeated indices
$i,j\in\{1,2\}$ are summed)
\begin{equation}\label{eq:reflected}
 \widetilde u_t=\partial_i(a_{ij}\partial_j \widetilde u+b_i \widetilde u)+c_i\partial_i \widetilde u+d \widetilde u,
 \quad a=\kappa\,\mathrm{Id},\quad b=-\kappa\nabla\widetilde v,\quad
 c=-\nabla\kappa,\quad d=\nabla\kappa\cdot\nabla\widetilde v .
\end{equation}
The function $\kappa$ is continuous and positive up to the boundary. If we choose the chart so small that its domain lies in $B_r(x_0)$, we can therefore find constants $c_0,C_0>0$, which only depend on the chart, such that $c_0\le\kappa\le C_0$ holds. Furthermore, $\nabla\kappa$ is bounded there, and $\nabla\widetilde v$ is bounded for $T/2<t<T$ by \eqref{eq:udiv}. Thus the coefficients $b$, $c$ and $d$ of lower order are bounded, too. For an interior point we use $y=x-x_0$ in a
ball contained in $\Omega\cap B_r(x_0)$. In this case we have $a=\mathrm{Id}$, $b=-\nabla v$, and $c=d=0$.

\begin{figure}[!t]
\centering
\includegraphics[width=0.9\textwidth]{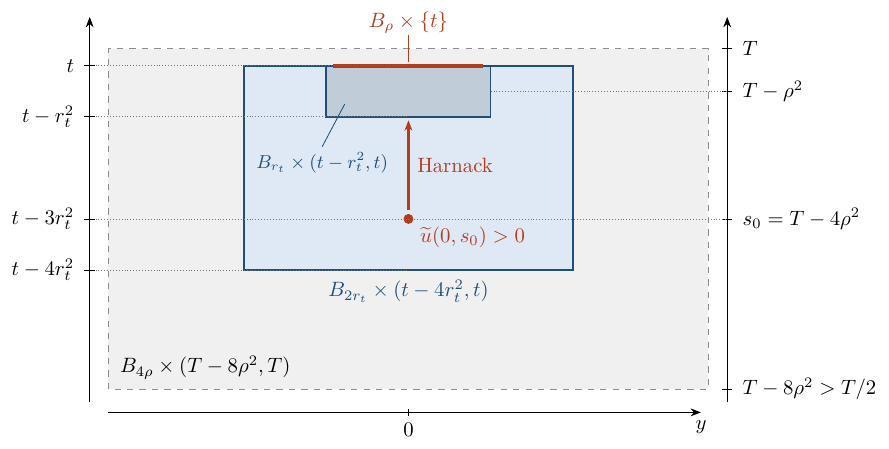}
\caption{Times and cylinders in the application of Harnack's inequality for one time $t$ with $T-\rho^2<t<T$. The times on the left depend on $t$, whereas the times on the right are fixed. Since $t-3r_t^2=s_0$, the earlier point $(0,s_0)$ is the same for all these $t$. Harnack's inequality bounds $\widetilde u$ from below on $B_{r_t}\times(t-r_t^2,t)$, and thus also on $B_\rho\times\{t\}$, by a fixed multiple of $\widetilde u(0,s_0)$.}
\label{fig:harnack}
\end{figure}

\newpar
\emph{A lower bound uniform up to $T$.} Let us choose $\rho>0$ such that
$B_{4\rho}$ lies inside of this chart and that $T-8\rho^2>T/2$ holds.
We set $s_0=T-4\rho^2$. The strong maximum principle (with Neumann
boundary data) gives us $\widetilde u(0,s_0)>0$ because the initial mass was assumed to be nonzero.
For $T-\rho^2<t<T$, we take $r_t^2=(t-s_0)/3$ (see Figure~\ref{fig:harnack}). The full cylinder
$B_{2r_t}\times(t-4r_t^2,t)$ lies in the region where the bounds for the coefficients
hold, and we have $\rho\le r_t\le 2\rho/\sqrt3$.

\newpar
\emph{Rescaling to a fixed cylinder.} The cylinders $B_{2r_t}\times(t-4r_t^2,t)$ depend on $t$. To get a constant in Harnack's inequality which does not depend on $t$, we transform all of them to the same cylinder $B_2\times(-4,0)$. For this we put
\[
 \widehat u(z,\sigma)=\widetilde u(r_tz,t+r_t^2\sigma)\qquad\text{for }|z|<2\text{ and }{-4}<\sigma<0 .
\]
Thus $\sigma=-3$ corresponds to the time $t-3r_t^2=s_0$, and the cylinder $B_1\times(-1,0)$ corresponds to $B_{r_t}\times(t-r_t^2,t)$. Every derivative with respect to $z$ produces a factor $r_t$ and the derivative with respect to $\sigma$ a factor $r_t^2$. If we multiply \eqref{eq:reflected} by $r_t^2$, we therefore get
\[
 \partial_\sigma\widehat u=\partial_{z_i}(a_{ij}\partial_{z_j}\widehat u
 +r_tb_i\widehat u)+r_tc_i\partial_{z_i}\widehat u+r_t^2d\,\widehat u
 \quad\text{in }B_2\times(-4,0),
\]
where $a,b,c,d$ are evaluated at $(r_tz,t+r_t^2\sigma)$. The coefficients of this equation have bounds which do not depend on $t$: for $a=\kappa I$ we still have $c_0\le\kappa\le C_0$, since no factor $r_t$ appears in this term. The coefficients of lower order are now $r_tb$, $r_tc$ and $r_t^2d$. They are bounded uniformly in $t$, since $b$, $c$ and $d$ are bounded and $r_t\le2\rho/\sqrt3$.
\newpar
\emph{Application of Harnack's inequality.} The function $\widehat u$ is a positive solution of this equation. The parabolic Harnack inequality \cite{A68,AS67,M64,Tr68} compares the value of such a solution at an earlier time with its infimum on a later cylinder. Here it gives
\[
 \widehat u(0,-3)\le C\inf_{B_1\times(-1,0)}\widehat u ,
\]
where $C$ depends only on $c_0$, $C_0$ and the bounds for the coefficients of lower order, and thus not on $t$. In the original coordinates this means
\[
 \widetilde u(0,s_0)\le C\inf_{B_{r_t}\times(t-r_t^2,t)}\widetilde u
          \qquad(T-\rho^2<t<T).
\]
Because of $\rho\le r_t$ we have $B_\rho\subset B_{r_t}$. Furthermore, $\widetilde u$ is continuous at the time $t<T$, so that the lower bound on the time interval $(t-r_t^2,t)$ also holds at the time $t$ itself. Therefore we get
\[
 \widetilde u(y,t)\ge C^{-1}\,\widetilde u(0,s_0)>0
          \qquad\text{for all }y\in B_\rho\text{ and }T-\rho^2<t<T .
\]
The right-hand side is a fixed number, since neither the constant $C$ nor the point $(0,s_0)$ depends on $t$. This is the reason why the lower bound holds up to the time $T$.
\newpar
\emph{The lower bound for $u$.} Let us now go back to the coordinates $x$. We choose $0<R\le\rho$ so small that $B_R(x_0)$ contains no point of $\B$ and that the image of $\Ob\cap B_R(x_0)$ under the chart lies in $B_\rho$. We put $c=C^{-1}\widetilde u(0,s_0)>0$. Since $T-R^2\ge T-\rho^2$, the last estimate gives
\[
 u(x,t)\ge c\qquad\text{for all }x\in\Omega\cap B_R(x_0)\text{ and }T-R^2<t<T ,
\]
which is the first assertion of the theorem.
\newpar
\emph{The limiting measure.} Let us suppose that $u(t_j)\dd x\rightharpoonup\mu$ for a sequence $t_j\uparrow T$, and let $O=\Ob\cap B_R(x_0)$. The estimate $\mu(\B)<\lambda$ follows in three steps.
\begin{enumerate}[label=(\arabic*)]
\item \emph{The total mass.} If we take the constant function one as a test function, the conservation of mass gives $\mu(\Ob)=\lambda$.
\item \emph{The mass of $O$.} Let $\varphi\ge0$ be a continuous function on $\Ob$ which vanishes outside of $O$. The lower bound for $u$ gives
\[
 \int_{\Ob}\varphi\dd\mu=\lim_{j\to\infty}\int_\Omega\varphi u(t_j)\dd x\ge c\int_\Omega\varphi\dd x .
\]
Since $O$ is relatively open in $\Ob$, there are such functions $\varphi_n$ which increase to the indicator function of $O$. Letting $n\to\infty$ we see that $\mu(O)\ge c\,|\Omega\cap B_R(x_0)|>0$.
\item \emph{The mass of $\B$.} Since $\B\cap O=\emptyset$, the set $\B$ is contained in $\Ob\setminus O$. Thus
\[
 \mu(\B)\le\mu(\Ob)-\mu(O)
          \le\lambda-c\,|\Omega\cap B_R(x_0)|<\lambda .
\]
\end{enumerate}
This completes the proof of Theorem~\ref{thm:main}.
\qed

\section{Concentration and energy at a finite maximal time}\label{sec:prelim}

Theorem~\ref{thm:main} shows that a positive amount of mass remains outside of the blow-up set. To get the strict mass inequality in Corollary~\ref{cor:strict} from this, we have to know two more things: The number of the blow-up points has to be finite, and each of them has to carry at least the mass $\Mi$ in the interior, resp. $\Mb$ on the boundary. Both facts follow from Proposition~\ref{prop:NSS}, in which we recall the concentration estimates of \cite{NSS00,SS01} in the variables of \eqref{eq:KS}. For $\varepsilon>0$ the first fact requires that the free energy is bounded from below. In Lemma~\ref{lem:W} we show that this is true in all cases of Corollary~\ref{cor:global}.

\begin{proposition}[{see \cite{NSS00,SS01}}]\label{prop:NSS}
Let us assume (A) and that $T_{\max}<\infty$.
\begin{enumerate}[label=(\alph*)]
\item If $q\in\B$ is an isolated blow-up point, then for some $0<R<1$, $u(t)\dd x$ converges weakly as measures on $\Ob\cap B_R(q)$ to $m(q)\delta_q+f\dd x$ as $t\uparrow T_{\max}$. Here $f$ is nonnegative, integrable on $\Omega\cap B_R(q)$ and continuous on $(\Ob\cap B_R(q))\setminus\{q\}$. The mass $m(q)$ is at least $\Mi$ for $q\in\Omega$ and at least $\Mb$ for $q\in\partial\Omega$.
\item If $\varepsilon>0$ and $\inf_{0\le t<T_{\max}}\mathcal H_{\varrho}(t)>-\infty$, every point of $\B$ is isolated. If $\varepsilon=0$, every point of $\B$ is isolated without further assumption.
\item If $\Omega=B$ and the initial data are radially symmetric, then $\B=\{0\}$.
\end{enumerate}
\end{proposition}

For $\varepsilon=0$ the concentration theorem of \cite{SS01} for unit
degradation gives a finite blow-up set and a limiting measure with a continuous
regular density off that set and atomic masses at least $8\pi$ in the
interior and $4\pi$ at the boundary. The rescaling in
Section~\ref{sec:intro} preserves these atomic masses as well as the
interior or boundary location of each point. Thus we get statements (a) and (b) of Proposition~\ref{prop:NSS}.
Now let the initial data be radially symmetric. By uniqueness $u(\cdot,t)$ is radially symmetric for every
$t$. Let us suppose that $\B$ contains a point $q\ne0$, and let $x_k\to q$ and
$t_k\uparrow T_{\max}$ with $u(x_k,t_k)\to\infty$. For every rotation
$R_\theta$ we have $R_\theta x_k\to R_\theta q$ and
$u(R_\theta x_k,t_k)=u(x_k,t_k)\to\infty$, so $R_\theta q\in\B$. Thus the whole
circle $\{x:|x|=|q|\}$ would belong to $\B$, which contradicts the finiteness of
$\B$. Since $\B$ is not empty, we get $\B=\{0\}$, which proves (c) for $\varepsilon=0$. For $\varepsilon>0$ we follow
\cite[Theorems~1--3]{NSS00} and keep the relaxation coefficient in the
local estimates. If (a) and (b) hold, we can add the lower bounds for
the point masses and get $\#\B\le\lambda/\Mb$.
\newpar
\emph{The idea of the proof for $\varepsilon>0$.} Before we start with the calculations, let us explain what we have to do. Let $q$ be a point of $\Ob$. The main idea is to control the density near $q$ by its entropy, i.e. by the integral of $u\log u$ over a small neighbourhood of $q$. The proof consists of four steps.
\begin{enumerate}[label=(\Roman*)]
\item \emph{A small mass gives a bounded entropy.} With help of a local energy we show that the entropy near $q$ stays bounded up to the time $T_{\max}$ if the mass near $q$ stays below a constant $c_*>0$. It is important that $c_*$ is the same for every point $q$.
\item \emph{A bounded entropy gives a bounded density.} If the entropy near $q$ is bounded, we improve the estimates for $u$ and $\nabla v$ alternately on smaller and smaller neighbourhoods of $q$, until we see that $u$ is bounded near $q$. Thus $q$ is not a blow-up point. Together with (I) this means that near a blow-up point the mass cannot stay below $c_*$.
\item \emph{The blow-up points are isolated.} Since the total mass is $\lambda$, there can only be finitely many points with this property. To make this precise we need that $u(t)\dd x$ converges to one limiting measure as $t\uparrow T_{\max}$, and this is the place where we use the lower bound for the free energy. This gives (b). For radially symmetric data we do not need this bound: A blow-up point $q\ne0$ would lead to arbitrarily many disjoint neighbourhoods with the same mass, which is not possible. This gives (c).
\item \emph{The sharp lower bound for the mass.} The constant $c_*$ is not the sharp one. To get the values $\Mi$ and $\Mb$ we consider an annulus around an isolated blow-up point $q$. There $u$, $v$ and their derivatives are bounded, and by Theorem~\ref{thm:main} also $\log u$ is bounded. Thus the localized free energy is bounded from above up to the time $T_{\max}$. If the mass near $q$ were smaller than $\Mi$, resp. $\Mb$, then the Moser--Trudinger inequality would give a bound for the entropy near $q$, and by (II) the point $q$ would not be a blow-up point. This gives (a).
\end{enumerate}
\newpar
Let $T=T_{\max}<\infty$, $\varepsilon>0$ and $\varrho\ge0$. (The case
$\varrho=0$ is needed in Remark~\ref{rem:meanfree}.)
First we show that $v$ stays bounded in $L^p(\Omega)$ up to the time $T$ for
every $1\le p<\infty$. With $\mathcal P_h=e^{h(\Delta_N-\varrho)}$ as in
Section~\ref{sec:proof} the variation-of-constants formula on $[0,t]$ gives
\[
 v(t)=\mathcal P_{t/\varepsilon}v_0+\varepsilon^{-1}\int_0^t\mathcal P_{(t-s)/\varepsilon}u(s)\dd s .
\]
We have $\|\mathcal P_hv_0\|_p\le\|v_0\|_p$. Furthermore, for every function $g\in L^1(\Omega)$ we have the smoothing estimate
\[
 \|\mathcal P_hg\|_p\le C_p(1+h^{-1+1/p})\|g\|_1\qquad(h>0),
\]
where $C_p$ depends neither on $g$ nor on $h$. We apply this estimate to $g=u(s)$. By the conservation of mass we have $\|u(s)\|_1=\lambda$. We put
$h=(t-s)/\varepsilon$, so the factor $1/\varepsilon$ in front of the integral cancels. Thus
we get
\begin{equation}\label{eq:v-Lp}
\begin{aligned}
 \|v(t)\|_p&\le \|v_0\|_p+C_p\lambda\int_0^{T/\varepsilon}(1+h^{-1+1/p})\dd h\\
 &=\|v_0\|_p+C_p\lambda\big(T/\varepsilon+p\,(T/\varepsilon)^{1/p}\big)<\infty
\end{aligned}
\end{equation}
uniformly for $0<t<T$. Furthermore, $v\ge0$, since $v_0$ and $u$ are
nonnegative and $\mathcal P_h$ preserves nonnegativity.
\newpar
Let us fix $0<t_0<T$. All constants below are uniform in $t\in(t_0,T)$. Of course only the times close to $T$ are of interest here, since the classical solution is bounded on every interval $[t_0,T']$ with $T'<T$.
\newpar
Now we start with step (I). For this we need suitable cutoff functions and the derivative of a local energy.
\newpar
\emph{Cutoff functions.} We work in a small neighbourhood of a point $q\in\Ob$. By a \emph{patch} $P$ we mean a neighbourhood of $q$ relative to $\Ob$, and an integral over $P$ is an integral over $P\cap\Omega$. The boundary of $P$ can consist of two parts, namely a part inside of $\Omega$ (we call it the artificial edge of the patch) and a part of $\partial\Omega$. A \emph{cutoff function} in $P$ is a smooth function $0\le\phi\le1$ which is equal to one on a smaller neighbourhood of $q$, vanishes near the artificial edge and satisfies $\partial_\nu\phi=0$ on $\partial\Omega$. Because of the last condition we also call it a \emph{Neumann cutoff}. For $q\in\Omega$ we can take a usual cutoff function with compact support in $\Omega$. For $q\in\partial\Omega$ we use a conformal chart $X$ as in Section~\ref{sec:proof} and choose $\phi$ as an even function of $y_2$. Then $\partial_2\phi=0$ on $y_2=0$, and since $X$ preserves angles, we get $\partial_\nu\phi=0$ on $\partial\Omega$. Furthermore, we may assume that
\[
 |\nabla\phi|\le C_\phi\phi^{5/6}\quad\text{and}\quad |\Delta\phi|\le C_\phi\phi^{2/3} .
\]
To see this we replace a given cutoff function $\zeta$ by $\phi=\zeta^6$, since $\nabla\phi=6\zeta^5\nabla\zeta$ and $\Delta\phi=6\zeta^5\Delta\zeta+30\zeta^4|\nabla\zeta|^2$.
\newpar
\emph{Derivative of the local energy.} Let us use the notations
\[
 H_\phi=\int\phi\left(u\log u+\frac{\varepsilon}{2}(|\nabla v|^2+\varrho v^2)\right),\quad
 F_\phi=\int\phi\frac{|\nabla u|^2}{u},\quad X_\phi=\int\phi u^2,\quad Y_\phi=\int\phi v_t^2.
\]
We differentiate the two parts of $H_\phi$ separately. In all integrations by parts the boundary terms vanish, since $\partial_\nu u=\partial_\nu v=\partial_\nu\phi=0$ on $\partial\Omega$. For the first part the cell density equation gives us
\begin{align*}
 \frac{\dd}{\dd t}\int\phi u\log u
 &=-\int\nabla\big(\phi(1+\log u)\big)\cdot(\nabla u-u\nabla v)\\
 &=-F_\phi+\int\phi\nabla u\cdot\nabla v-\int(1+\log u)\nabla u\cdot\nabla\phi
   +\int u(1+\log u)\nabla v\cdot\nabla\phi .
\end{align*}
Here we have
\[
 \int\phi\nabla u\cdot\nabla v=-\int\phi u\Delta v-\int u\nabla v\cdot\nabla\phi,
 \qquad
 -\int(1+\log u)\nabla u\cdot\nabla\phi=\int u\log u\,\Delta\phi ,
\]
since $(1+\log u)\nabla u=\nabla(u\log u)$. Inserting $\Delta v=\varepsilon v_t+\varrho v-u$ we get
\[
 \frac{\dd}{\dd t}\int\phi u\log u+F_\phi+\varrho\int\phi uv
 =X_\phi-\varepsilon\int\phi uv_t+\int u\log u\,\Delta\phi+\int u\log u\,\nabla v\cdot\nabla\phi .
\]
For the second part of $H_\phi$ the signal equation gives in the same way
\[
 \frac{\varepsilon}{2}\frac{\dd}{\dd t}\int\phi(|\nabla v|^2+\varrho v^2)
 =\varepsilon\int\phi u v_t-\varepsilon^2Y_\phi-\varepsilon\int v_t\nabla v\cdot\nabla\phi .
\]
If we add these two identities, the terms with $\varepsilon\int\phi uv_t$ cancel. Thus we get
\[
 H_\phi'+F_\phi+\varrho\int\phi uv+\varepsilon^2Y_\phi
  =X_\phi+\int u\log u\,\Delta\phi
    +\int u\log u\,\nabla v\cdot\nabla\phi
    -\varepsilon\int v_t\nabla v\cdot\nabla\phi .
\]
\newpar
\emph{Estimate of the cutoff terms.} The last three terms contain derivatives of $\phi$, and we have to show that they can be controlled by $F_\phi$, $X_\phi$ and $Y_\phi$. In the second of these terms we integrate by parts once more to remove the gradient of $v$, i.e.
\[
 \int u\log u\,\nabla v\cdot\nabla\phi
 =-\int v(1+\log u)\nabla u\cdot\nabla\phi-\int v\,u\log u\,\Delta\phi .
\]
For the first integral on the right-hand side we use $|\nabla\phi|\le C_\phi\phi^{1/2}\phi^{1/3}$ and H\"older's inequality with the exponents $6$, $2$ and $3$. Thus
\begin{align*}
 \int|v(1+\log u)\nabla u\cdot\nabla\phi|
 &\le C_\phi\|v\|_6\,\big\|\sqrt{\phi/u}\,\nabla u\big\|_2\,
                         \big\|\phi^{1/3}\sqrt u(1+\log u)\big\|_3\\
 &\le C_\phi\|v\|_6F_\phi^{1/2}(1+X_\phi)^{1/3},
\end{align*}
where the last step follows from $s^{3/2}|1+\log s|^3\le C(1+s^2)$ for $s>0$. For the two terms with $\Delta\phi$ we use $|\Delta\phi|\le C_\phi\phi^{2/3}$ and H\"older's inequality with the exponents $3$ and $3/2$. Since $|s\log s|^{3/2}\le C(1+s^2)$, we get
\[
 \int(1+|v|)|u\log u|\,|\Delta\phi|
 \le C_\phi\|1+|v|\|_3\left(\int\phi|u\log u|^{3/2}\right)^{2/3}
 \le C_\phi(1+\|v\|_3)(1+X_\phi)^{2/3}.
\]
By \eqref{eq:v-Lp} the norms $\|v\|_p$ with $p=2,3,6$ are bounded uniformly for $t_0<t<T$. (The case $p=2$ is needed in the next estimate.) Now only the last term is left, and for this we set $A=\int\phi^{2/3}|\nabla v|^2$.
To control this term, we use $v\tilde\phi$ with $\tilde\phi=\phi^{2/3}$ as a test function in $-\Delta v=u-\varrho v-\varepsilon v_t$. Since $0\le\tilde\phi\le\sqrt\phi$ and $|\nabla\tilde\phi|^2/\tilde\phi\le C_\phi$ where $\tilde\phi>0$, Cauchy--Schwarz and $ab\le (a^2+b^2)/2$ give
\begin{align*}
 A+\varrho\int\tilde\phi v^2
 &=\int\tilde\phi uv-\varepsilon\int\tilde\phi v v_t-\int v\nabla v\cdot\nabla\tilde\phi\\
 &\le (X_\phi^{1/2}+\varepsilon Y_\phi^{1/2})\|v\|_2
       +\tfrac12 A+\tfrac12\int_{\{\tilde\phi>0\}}v^2|\nabla\tilde\phi|^2/\tilde\phi .
\end{align*}
Therefore $A\le C_\phi(1+X_\phi^{1/2}+\varepsilon Y_\phi^{1/2})$. Also $|\nabla\phi|/\sqrt\phi\le C_\phi\sqrt{\tilde\phi}$. Thus we see that
\[
 \varepsilon\left|\int v_t\nabla v\cdot\nabla\phi\right|
 \le C_\phi\varepsilon Y_\phi^{1/2}
 (1+X_\phi^{1/2}+\varepsilon Y_\phi^{1/2})^{1/2}
\]
holds. We write $Z=\varepsilon Y_\phi^{1/2}$. The terms on the right-hand side are bounded by a constant times $Z+Z X_\phi^{1/4}+Z^{3/2}$.  Applying Young's inequality twice gives us $Z X_\phi^{1/4}\le \eta Z^2+C_\eta X_\phi^{1/2}\le\eta(Z^2+X_\phi)+C'_\eta$. In the same way we can estimate $Z+Z^{3/2}$ by $\eta Z^2+C_\eta$ and $F_\phi^{1/2}(1+X_\phi)^{1/3}$ by $\eta F_\phi+C_\eta(1+X_\phi)^{2/3}$. If we choose these coefficients small enough one after the other, all the cutoff terms together are at most $\tfrac12F_\phi+X_\phi+\tfrac12Z^2+C$. Since $u,v\ge0$, this leads us to
\begin{equation}\label{eq:eps-local-entropy}
 H_\phi'+\tfrac12 F_\phi+\tfrac{\varepsilon^2}{2}Y_\phi\le 2X_\phi+C.
\end{equation}
The coefficients of $F_\phi$ and $X_\phi$ are independent of the cutoff, while the constant $C$ may depend on the cutoff and the system parameters.
\newpar
To obtain a mass threshold independent of the cutoff, let $K_\Omega$ be a constant in the two-dimensional Sobolev estimate
$\|z\|_2\le K_\Omega(\|\nabla z\|_1+\|z\|_1)$ on $\Omega$.
For $z=u\sqrt\phi$ the part of $\|\nabla z\|_1$ with $\nabla u$ is at most $(M_\phi F_\phi)^{1/2}$ because of the Cauchy--Schwarz inequality, where $M_\phi(t)=\int_{\Omega\cap\supp\phi}u(x,t)\dd x$. The remaining part is bounded by $\lambda\|\nabla\sqrt\phi\|_\infty$. Thus
\[
 X_\phi\le 2K_\Omega^2 M_\phi F_\phi+C_{\phi,\lambda}.
\]
If the mass of a neighbourhood stays below $c_*=1/(16K_\Omega^2)$ for $t_0<t<T$, we choose $\phi$ such that it is supported there and equal to one on a smaller neighbourhood. Then $2X_\phi\le4K_\Omega^2 M_\phi F_\phi+C\le F_\phi/4+C$, so \eqref{eq:eps-local-entropy} gives us
\[
 H_\phi'+\tfrac14 F_\phi+\tfrac{\varepsilon^2}{2}Y_\phi\le C .
\]
Since $F_\phi$ and $Y_\phi$ are nonnegative, we get $H_\phi'\le C$, and an integration from $t_0$ to $t$ gives
\[
 H_\phi(t)\le H_\phi(t_0)+C(T-t_0)\qquad(t_0<t<T).
\]
The right-hand side is finite and does not depend on $t$. Now we want to get a bound for the entropy from this. The two terms with the signal in $H_\phi$ are nonnegative, so that $\int\phi u\log u\le H_\phi(t)$. Furthermore, we have $0\le\phi\le1$ and $u\log u+e^{-1}\ge0$. Therefore
\[
 \int_{\{\phi=1\}}(u\log u+e^{-1})\le\int\phi\,(u\log u+e^{-1})\le H_\phi(t)+\frac{|\Omega|}e ,
\]
and thus the integral on the left-hand side is bounded uniformly for $t_0<t<T$. Let us remark that this bound depends on $\phi$ and thus on the size of the neighbourhood. The threshold $c_*$, however, only depends on $K_\Omega$. Therefore it is the same for every point of $\Ob$ and for every size of the neighbourhood. This completes step (I).
\newpar
Now we come to step (II). Let us suppose that $\int_P(u\log u+e^{-1})\le E$ for $t_0<t<T$, and let us take a new cutoff supported in $P$. For $L>1$, the part of the mass in $P$ where $u>L$ is at most $E/\log L$. We write $(s)_+=\max(s,0)$ and set $z_L=(u-L)_+\sqrt\phi$. For the part of $\|\nabla z_L\|_1$ with the derivative of $u$ we have
\[
 \int_{\{u>L\}}\sqrt\phi\,|\nabla u|
 \le F_\phi^{1/2}\left(\int_{P\cap\{u>L\}}u\right)^{1/2}
 \le (EF_\phi/\log L)^{1/2}.
\]
The part with the derivative of $\sqrt\phi$ and the $L^1$ norm of $z_L$ are bounded by $C_\phi\lambda$. If we apply the Sobolev estimate to $z_L$ and use $u^2\le2(u-L)_+^2+2L^2$, we get
\[
 X_\phi\le\frac{4K_\Omega^2E}{\log L}F_\phi+C_{\phi,\lambda,L}.
\]
We choose $L$ such that $8K_\Omega^2 E/\log L\le1/4$. Now we integrate \eqref{eq:eps-local-entropy} and get a uniform upper bound for $H_\phi(t)$ and a bound for the time integral of $F_\phi+\varepsilon^2Y_\phi$, since $H_\phi(t)\ge-|\Omega|/e$. By the last estimate the time integral of $X_\phi$ is bounded, too. Thus on each smaller neighbourhood $P_1$ on which $\phi=1$ we have
\begin{equation}\label{eq:local-L2-spacetime}
 \sup_{t_0<t<T}\int_{P_1}|\nabla v|^2+
 \int_{t_0}^T\int_{P_1}(u^2+v_t^2)<\infty .
\end{equation}
Our next aim is to show that on a smaller patch the $L^2$ norm of the density is bounded uniformly in time. Since the density equation contains the term $u\nabla v$, we first need a better estimate for $\nabla v$. Therefore we show with help of \eqref{eq:local-L2-spacetime} that $\nabla v$ belongs to $L^4(P_2\times(t_0,T))$. Here $P_2$ is a smaller patch whose relative closure lies in $P_1$. We choose a smooth Neumann cutoff $\zeta$ which is supported in $P_1$ and equal to one on $P_2$, and we extend $\zeta v$ and similar products by zero to $\Omega$.
\newpar
For this we use the following notations. Let $g$ be a function on $\Omega\times(t_0,T)$. The space-time $L^p$ norm of $g$ is its norm in $L^p(\Omega\times(t_0,T))$, i.e. $\big(\int_{t_0}^T\int_\Omega|g|^p\dd x\dd t\big)^{1/p}$. Furthermore, we write $g\in L^p_tH^k_x$ if the function $t\mapsto\|g(\cdot,t)\|_{H^k(\Omega)}$ belongs to $L^p(t_0,T)$. Thus $g\in L^2_tH^2_x$ means that $\int_{t_0}^T\|g(\cdot,t)\|_{H^2}^2\dd t$ is finite, and $g\in L^\infty_tH^1_x$ means that the $H^1$ norm of $g(\cdot,t)$ is bounded uniformly in $t$.
\newpar
Now we apply the product rule and insert the signal equation $\Delta v=\varepsilon v_t+\varrho v-u$. This gives
\[
 \Delta(\zeta v)=\zeta\Delta v+2\nabla\zeta\cdot\nabla v+v\Delta\zeta
 =\zeta(\varepsilon v_t+\varrho v-u)+2\nabla\zeta\cdot\nabla v+v\Delta\zeta .
\]
Here $\zeta v_t$ and $\zeta u$ belong to $L^2(\Omega\times(t_0,T))$ by
\eqref{eq:local-L2-spacetime}. The same holds for the terms with $\nabla v$ and
$v$, since their $L^2$ norms over the support of $\zeta$ are bounded uniformly
in $t$ and $T<\infty$. Thus $\Delta(\zeta v)\in L^2(\Omega\times(t_0,T))$.
Since $\partial_\nu(\zeta v)=0$, the elliptic estimate
$\|w\|_{H^2}\le C(\|\Delta w\|_2+\|w\|_2)$ for functions with homogeneous
Neumann data, applied at almost every time $t$, gives
$\zeta v\in L^2_tH^2_x$. Furthermore, $\zeta v\in L^\infty_tH^1_x$ by
\eqref{eq:local-L2-spacetime}. The two-dimensional interpolation inequality
$\|g\|_4^2\le C\|g\|_2(\|\nabla g\|_2+\|g\|_2)$ applied to $\nabla(\zeta v)$
gives, after squaring and integrating over $t_0<t<T$,
\[
 \int_{t_0}^T\|\nabla(\zeta v)\|_4^4\dd t
 \le C\sup_{t_0<t<T}\|\zeta v(t)\|_{H^1}^2
             \int_{t_0}^T\|\zeta v(t)\|_{H^2}^2\dd t<\infty .
\]
Thus $b:=\nabla v$ belongs to $L^4(P_2\times(t_0,T))$, since $\zeta=1$ on $P_2$.
\newpar
Let us choose another smooth Neumann cutoff $\eta$ supported in $P_2$, equal to one on a still smaller patch about the same point. We write $\Lambda(t)=\int(\eta u(t))^2$ and $\beta(t)=\|b(t)\|_{L^4(\supp\eta)}$, and we test the density equation with $\eta^2u$. An integration by parts gives us the term $-\int\eta^2|\nabla u|^2$ from the diffusion and the three error terms $-2\int\eta u\nabla\eta\cdot\nabla u$, $\int\eta^2u b\cdot\nabla u$, and $2\int\eta u^2 b\cdot\nabla\eta$. With Young's inequality we can absorb the terms with the gradient of the density into one half of the first integral, and we can estimate the last product in the same way. Thus we get
\[
 \tfrac12 \Lambda'+\tfrac12\int\eta^2|\nabla u|^2
 \le C\int u^2|\nabla\eta|^2+C\int (\eta u)^2|b|^2 .
\]
We now put $A_1=\|\eta\nabla u\|_2$ and $A_2=\|u\nabla\eta\|_2$. H\"older's inequality and the same two-dimensional interpolation inequality, now with $g=\eta u$, give us
\begin{align*}
 \int(\eta u)^2|b|^2
 &\le \beta(t)^2\|\eta u\|_4^2
 \le C \beta(t)^2\sqrt \Lambda\,(A_1+A_2+\sqrt \Lambda)\\
 &\le \gamma_0 A_1^2+C_{\gamma_0}A_2^2+C_{\gamma_0}(1+\beta(t)^4)\Lambda .
\end{align*}
Here the last line uses $a_1a_2\le\gamma_0 a_1^2+a_2^2/(4\gamma_0)$ for $a_1=A_i$ and $a_2=C \beta(t)^2\sqrt \Lambda$, and $\beta^2\le1+\beta^4$. We now choose $\gamma_0>0$ small enough to absorb the $A_1^2$ term into the diffusion. With $g_1=C(1+\beta^4)$ and $g_2=C A_2^2$, the result is $\Lambda'\le g_1 \Lambda+g_2$. Multiplication by $\exp(-\int_{t_0}^tg_1)$ gives us
\[
 \Lambda(t)\le \left(\Lambda(t_0)+\int_{t_0}^T g_2(s)\dd s\right)
                \exp\left(\int_{t_0}^T g_1(s)\dd s\right)<\infty .
\]
Both integrals are finite by \eqref{eq:local-L2-spacetime} and the space-time $L^4$ estimate for $b$.
\newpar
So far we only know that $b=\nabla v$ belongs to $L^4(P_2\times(t_0,T))$. With help of the last estimate for $u$ we now show that on a smaller patch the $L^4$ norm of $b(t)$ is bounded uniformly in $t$. Let $P_3$ be the patch on which $\eta=1$. By the last estimate $\|u(t)\|_{L^2(P_3)}$ is bounded uniformly for $t_0<t<T$. We choose a smaller patch $P_4$ and $r>0$ such that $|x-y|\ge r$ for all $x\in P_4$ and $y\in\Omega\setminus P_3$. As in Section~\ref{sec:proof} we split $u=u_1+u_2$ into the near part $u_1=u\mathbf1_{P_3}$ and the far part $u_2=u\mathbf1_{\Omega\setminus P_3}$. With $t_*=t_0/2$ the variation-of-constants formula on $[t_*,t]$ gives
\[
 v(t)=\mathcal P_{(t-t_*)/\varepsilon}v(t_*)+v_1(t)+v_2(t),\qquad
 v_i(t)=\varepsilon^{-1}\int_{t_*}^t\mathcal P_{(t-s)/\varepsilon}u_i(s)\dd s .
\]
Let us consider the gradients of these three terms on $P_4$ one after the other. For $t\ge t_0$ we have $(t-t_*)/\varepsilon\ge t_0/(2\varepsilon)$, and $v(t_*)$ is bounded. Thus the gradient of the first term is bounded as in Section~\ref{sec:proof}.
\newpar
For the near part we use \eqref{eq:kernel} with $|\beta|=1$ and Young's inequality for convolutions. For every $g\in L^p(\Omega)$ this gives
\[
 \|\nabla \mathcal P_hg\|_q\le Ch^{-(1/2+1/p-1/q)}\|g\|_p
 \qquad(1\le p\le q\le\infty,\ 0<h\le T/\varepsilon).
\]
We apply this estimate to $g=u_1(s)$ with $p=2$, $q=4$ and $h=(t-s)/\varepsilon$. Then the exponent of $h$ is $-3/4$, and the factor $1/\varepsilon$ in front of the integral cancels. Thus we get
\[
 \|\nabla v_1(t)\|_4\le C\sup_{t_*<s<T}\|u_1(s)\|_2
 \int_0^{T/\varepsilon}h^{-3/4}\dd h<\infty .
\]
Here the supremum is finite, since for $s>t_0$ we have the uniform $L^2$ estimate on $P_3$ and for $t_*\le s\le t_0$ the classical solution is bounded.
\newpar
For the far part we do not have an $L^2$ bound. However, the mass of $u_2$ is at most $\lambda$, and its support has at least the distance $r$ from every point $x\in P_4$. Thus, as in Section~\ref{sec:proof}, we have
\[
 |\nabla v_2(x,t)|\le C\lambda\int_0^{T/\varepsilon}h^{-3/2}e^{-r^2/(Ch)}\dd h
 \le C\lambda/r\qquad(x\in P_4).
\]
Therefore $b$ is bounded in $L^4(P_4)$ uniformly in $t\in(t_0,T)$. In the
following steps we use such estimates on a finite number of smaller and smaller
patches. For $z=\eta u$ with a new Neumann cutoff we compute $\Delta(\eta u)$ and $\nabla\cdot(\eta u b)$ and get the localized density equation
\[
 z_t-\Delta z=-\nabla\cdot(\eta u b+2u\nabla\eta)
                    +u(\Delta\eta+b\cdot\nabla\eta).
\]
Since $b\cdot\nu=\partial_\nu v=0$ and $\partial_\nu\eta=0$, the function $z$ satisfies the Neumann condition, and the source in divergence form has zero normal component. By H\"older's inequality with $1/2+1/4=3/4$ the product $ub$ is bounded in $L^{4/3}$ uniformly on the support of $\eta$ and of its derivatives. The terms which contain only $u$ are controlled by its local $L^2$ bound, and $u b\cdot\nabla\eta$ is bounded in $L^{4/3}$ in the same way. The Neumann heat estimate for the divergence term, which one gets by differentiating the kernel in the source variable, has the exponent $1/2+3/4-1/3=11/12$ from $L^{4/3}$ to $L^3$. For the other term the exponent is $3/4-1/3=5/12$. The variation-of-constants formula on $[t_0,t]$ gives
\begin{align*}
 z(t)=e^{(t-t_0)\Delta_N}z(t_0)
 &-\int_{t_0}^te^{(t-s)\Delta_N}\nabla\cdot(\eta ub+2u\nabla\eta)(s)\dd s\\
 &+\int_{t_0}^te^{(t-s)\Delta_N}\big(u(\Delta\eta+b\cdot\nabla\eta)\big)(s)\dd s .
\end{align*}
The first term is bounded, since $z(t_0)$ is smooth. In both integrals the
sources are bounded in $L^{4/3}$ uniformly in time. With $h=t-s$ and the two
exponents from above we get
\[
 \|z(t)\|_3\le C+C\int_0^{T-t_0}(1+h^{-11/12}+h^{-5/12})\dd h<\infty .
\]
Thus $u$ is bounded in $L^3$ on a smaller patch uniformly in $t\in(t_0,T)$. Now
we repeat these arguments with this better estimate for $u$:
\begin{enumerate}[label=(\arabic*)]
\item The gradient estimate for the signal with $p=3$ and $q=\infty$ has the
exponent $1/2+1/3=5/6$. Therefore $b$ is bounded in $L^\infty$ on a smaller patch.
\item We choose a new cutoff function $\eta$ supported in this patch. Then both
sources in the equation for $z=\eta u$ are bounded in $L^3$. The estimates from
$L^3$ to $L^\infty$ have the exponent $5/6$ for the divergence term and $1/3$
for the other term. This shows that $z$ is bounded in $L^\infty$.
\end{enumerate}
In each step the exponents are strictly less than one, so the time integrals
are finite. Let us summarize what we have shown for a patch $P$ of a point
$q\in\Ob$.
\newpar
\emph{Local entropy criterion.} If $\int_P(u\log u+e^{-1})$ is bounded
uniformly for $t_0<t<T$, then $u$ is bounded on a smaller patch of $q$
uniformly for $t_0<t<T$. Therefore $q\notin\B$.
\newpar
\emph{Local mass criterion.} If $q\in\B$, then every patch $P$ of $q$ satisfies
\[
 \limsup_{t\uparrow T}\int_Pu(t)\ge c_* .
\]
To see this, let us suppose that this limit superior is less than $c_*$. Then we can
choose $t_0<T$ such that $\int_Pu(t)<c_*$ for all $t_0<t<T$. As we have shown
above, this gives a uniform entropy bound on a smaller patch. By the local
entropy criterion $u$ stays bounded near $q$ up to the time $T$, which
contradicts $q\in\B$. This completes step (II).
\newpar
In step (III) we first prove (b). Let us suppose that the full energy is bounded from below, and write $D(t)=\int u|\nabla(\log u-v)|^2$. By \eqref{eq:W-dissipation}, $\int_{t_0}^T D(t)\dd t<\infty$. For $t_0<s<t<T$ and $\psi\in C^1(\Ob)$, integration of the cell-density equation and Cauchy--Schwarz give us
\[
 \left|\int_\Omega\psi\,[u(t)-u(s)]\right|
 \le\|\nabla\psi\|_\infty\sqrt{\lambda(t-s)}\,
             \left(\int_s^t D(\sigma)\dd\sigma\right)^{1/2}.
\]
Since $T<\infty$ and $\int_{t_0}^TD(\sigma)\dd\sigma<\infty$, the right-hand
side tends to zero as $s,t\uparrow T$. Thus the limit of $\int_\Omega\psi u(t)$
as $t\uparrow T$ exists for every $\psi\in C^1(\Ob)$.
\newpar
Now let $\psi\in C(\Ob)$. We choose functions $\psi_n\in C^1(\Ob)$ which
converge to $\psi$ uniformly on $\Ob$. Since $u(t)$ and $u(s)$ both have the
mass $\lambda$, we get
\[
 \left|\int_\Omega\psi\,[u(t)-u(s)]\right|
 \le2\lambda\|\psi-\psi_n\|_\infty
  +\left|\int_\Omega\psi_n\,[u(t)-u(s)]\right| .
\]
For a fixed $n$ the last term tends to zero as $s,t\uparrow T$, and the first
term on the right-hand side is as small as we want if $n$ is large. Therefore
the limit exists for every $\psi\in C(\Ob)$, too. It is linear in $\psi$,
nonnegative for $\psi\ge0$ and equal to $\lambda$ for $\psi=1$. By the Riesz
representation theorem there is exactly one measure $\mu$ on $\Ob$ such that
\[
 \lim_{t\uparrow T}\int_\Omega\psi u(t)=\int_{\Ob}\psi\dd\mu
 \qquad\text{for all }\psi\in C(\Ob),
\]
and $\mu(\Ob)=\lambda$. Thus $u(t)\dd x$ converges weakly to the same measure
$\mu$ along every sequence of times $t\uparrow T$.
\newpar
Let us now show that $\mu$ has at least the mass $c_*$ at every blow-up point.
Let $q\in\B$ and $r>0$. We choose $\psi_r\in C(\Ob)$ such that
$0\le\psi_r\le1$, $\psi_r=1$ on $\Ob\cap B_{r/2}(q)$ and $\psi_r=0$ on
$\Ob\setminus B_r(q)$. The local mass criterion on $B_{r/2}(q)$ gives
\[
 c_*\le\limsup_{t\uparrow T}\int_{\Omega\cap B_{r/2}(q)}u(t)
 \le\lim_{t\uparrow T}\int_\Omega\psi_ru(t)
 =\int_{\Ob}\psi_r\dd\mu
 \le\mu\big(\Ob\cap\overline{B_r(q)}\big).
\]
Letting $r\downarrow0$ gives $\mu(\{q\})\ge c_*$. Therefore $\#\B\le\lambda/c_*$. Let us now show that every $q\in\B$ is isolated. Since $\B$ is finite, we can choose $R>0$ such that $q$ is the only point of $\B$ in
$\Ob\cap\overline{B_R(q)}$. For $0<r<R$ the compact set
$\{x\in\Ob:\ r\le|x-q|\le R\}$ contains no point of $\B$. As we have seen at the
beginning of Section~\ref{sec:proof}, $u$ is bounded on such a set uniformly up
to the time $T$. Thus $q$ is isolated, which proves (b).
\newpar
\emph{Radially symmetric initial data.} Let us now prove (c) for $\varepsilon>0$.
Here we do not need a lower bound for the free energy, since the local mass
criterion is sufficient. Let $\Omega=B$ and let the initial data be radially
symmetric. Because of the uniqueness of the solution $u(\cdot,t)$ is radially
symmetric for every $0<t<T$, too. Let us suppose that there is a point $q\in\B$
with $q\ne0$. We choose an integer $k>\lambda/c_*$ and consider the $k$ points
\[
 q_j=R_{2\pi j/k}\,q,\qquad j=0,1,\dots,k-1 ,
\]
which are distinct and lie on the circle $|x|=|q|$. In particular, $q_0=q$. This
allows us to choose $r>0$ so small that the neighbourhoods $U_j=\Ob\cap B_r(q_j)$ are
pairwise disjoint. The rotation $R_{2\pi j/k}$ maps $U_0$ onto $U_j$, and
$u(\cdot,t)$ is radially symmetric. Therefore all these neighbourhoods contain the
same mass at each time, and the conservation of mass gives
\[
 k\int_{U_0}u(t)=\sum_{j=0}^{k-1}\int_{U_j}u(t)\le\int_\Omega u(t)=\lambda
 \qquad(0<t<T).
\]
Thus $\int_{U_0}u(t)\le\lambda/k<c_*$ for all $0<t<T$. On the other hand, $U_0$ is
a neighbourhood of the blow-up point $q$, and the local mass criterion gives
$\limsup_{t\uparrow T}\int_{U_0}u(t)\ge c_*$. This is a contradiction, so $\B$
contains no point $q\ne0$. Since $\B$ is not empty, we get $\B=\{0\}$, which
proves (c). This completes step (III).
\newpar
\emph{Bounds on regular annuli.} Now we come to step (IV), in which we prove the sharp lower bound for the mass at an isolated
point $q\in\B$. Below we will use cutoff functions which are equal to one near $q$
and which change their values only in an annulus around $q$. Therefore we first need
some bounds on such annuli. For $0<r<R$ let
\[
 K=\{x\in\Ob:\ r\le|x-q|\le R\} .
\]
If $K$ contains no point of $\B$, we call this closed annulus \emph{regular}. For a
regular annulus $K$ we want to show that there is a time $t_0<T$ such that
\[
 u,\quad \log u,\quad \nabla u,\quad v,\quad \nabla v,\quad v_t\quad\text{and}\quad D^2v
 \quad\text{are bounded on }K\times(t_0,T) .
\]
Here we follow \cite[Lemma~5.1]{NSS00}. The local estimates which we use have one
thing in common: To get a bound on an annulus one has to know the preceding bound on
a slightly larger annulus and from a slightly earlier time on. Therefore we choose
$\delta>0$ with $4\delta<r$ and put
\[
 K_i=\{x\in\Ob:\ r-(4-i)\delta\le|x-q|\le R+(4-i)\delta\},\qquad i=0,1,\dots,4 .
\]
Thus $K=K_4\subset K_3\subset K_2\subset K_1\subset K_0$, and each of these annuli
lies in the relative interior of the next larger one. Since $\B$ is closed and $K$
contains no point of $\B$, the largest annulus $K_0$ is also regular if $\delta$ is
small enough. Furthermore, we choose times $T/2\le t_1<t_2<t_3<t_4<T$ and put
$t_0=t_4$.
\newpar
As we have seen at the beginning of Section~\ref{sec:proof}, $u$ is bounded on
$K_0\times(0,T)$. We start with this bound and improve it in four steps. In step
$(i)$ we go over from $K_{i-1}$ to $K_i$ and get bounds on $K_i\times(t_i,T)$.
\begin{enumerate}[label=(\arabic*)]
\item \emph{Bounds for $v$ and $\nabla v$ on $K_1$.} The local drift bound of
Section~\ref{sec:proof} gives the bound for $\nabla v$. The same splitting
$u=u_1+u_2$ and \eqref{eq:kernel} with $\beta=0$ give the bound for $v$.
\item \emph{H\"older continuity of $u$ on $K_2$.} In the equation
$u_t-\Delta u=-\nabla\cdot(u\nabla v)$ the flux $u\nabla v$ is now bounded on
$K_1$. The local $L^p$ estimates for the heat equation with a right-hand side in
divergence form, applied with some $p>4$, and the parabolic embedding theorem
give constants $0<\alpha<1$ and $C>0$ such that
\[
 |u(x,t)-u(y,s)|\le C\big(|x-y|^\alpha+|t-s|^{\alpha/2}\big)
\]
for all $x,y\in K_2$ and $t_2<s,t<T$.
\item \emph{Bounds for $v_t$ and $D^2v$ on $K_3$.} The right-hand side $u$ of
the signal equation $\varepsilon v_t-\Delta v+\varrho v=u$ is now H\"older continuous.
Thus the local Schauder estimates (see for example \cite{Lie96}) show that $v_t$ and $D^2v$ are bounded and
H\"older continuous.
\item \emph{Bound for $\nabla u$ on $K_4=K$.} By (2) and (3) the flux
$u\nabla v$ is H\"older continuous. Therefore the Schauder estimate for
equations in divergence form gives a bound for $\nabla u$.
\end{enumerate}
If $K$ meets $\partial\Omega$, we use smooth boundary charts near the points of
$K\cap\partial\Omega$ and the corresponding estimates for the homogeneous Neumann
condition. This is possible, since $\partial_\nu u=\partial_\nu v=0$ on
$\partial\Omega$, and thus the flux $u\nabla v$ has no normal component there.
\newpar
\emph{The bounds hold up to the time $T$.} To see this we apply the estimates of
step $(i)$ on $K_i\times(t_i,T')$ with $T'<T$, where the solution is smooth. The
constants depend on the annuli, on the times $t_1,\dots,t_4$ and on the bounds of
the preceding steps, but not on $T'$. Thus we can let $T'\uparrow T$.
\newpar
\emph{The limit of $u$ as $t\uparrow T$.} The estimate in (2) with $x=y$ gives
\[
 |u(x,t)-u(x,s)|\le C|t-s|^{\alpha/2}\qquad\text{for all }x\in K\text{ and }t_0<s,t<T ,
\]
where $C$ does not depend on $x$. Therefore the Cauchy criterion is satisfied uniformly
on $K$, and $u(\cdot,t)$ converges uniformly on $K$ as $t\uparrow T$. The limit
\[
 f(x)=\lim_{t\uparrow T}u(x,t)
\]
is continuous on $K$, since it is a uniform limit of continuous functions. Now we
use that $q$ is isolated. Therefore we can choose the outer radius $R>0$ such that
the annuli $\{x\in\Ob:\ r\le|x-q|\le R\}$ are regular for all $0<r<R$. On each of
them we get the same function $f$, since $f(x)$ is the pointwise limit of $u(x,t)$.
Letting $r\downarrow0$ we see that $f$ is defined and continuous on
$(\Ob\cap B_R(q))\setminus\{q\}$.
\newpar
\emph{The bound for $\log u$.} By Theorem~\ref{thm:main} for every $x\in K$ there
are $R_x>0$ and $c_x>0$ such that
\[
 u\ge c_x\quad\text{in }\big(\Omega\cap B_{R_x}(x)\big)\times(T-R_x^2,T) .
\]
Since $K$ is compact, finitely many of the balls $B_{R_x}(x)$ cover $K$. Let $c>0$
be the smallest of the corresponding constants $c_x$. If we choose $t_0$ closer to
$T$ if necessary, we get $u\ge c$ on $K\times(t_0,T)$. (At the points of
$K\cap\partial\Omega$ this follows from the continuity of $u(\cdot,t)$.) Together
with the upper bound for $u$ this shows that $\log u$ is bounded on
$K\times(t_0,T)$, too.
\newpar
Let $0\le\phi\le1$ be a smooth function which is equal to one on an inner ball around $q$ and which only changes its values in a regular annulus. With $Q=\log u-v$ we define the localized free energy by
\[
 \mathcal H_{\varrho,\phi}
 =\int\phi\big[u\log u-uv+\tfrac12(|\nabla v|^2+\varrho v^2)\big].
\]
Its derivative is given by
\[
 \mathcal H_{\varrho,\phi}'=-\int\phi u|\nabla Q|^2-\varepsilon\int\phi v_t^2
          -\int\big((1+Q)u\nabla Q+v_t\nabla v\big)\cdot\nabla\phi .
\]
Let us compute this derivative in three steps.
\begin{enumerate}[label=(\arabic*)]
\item \emph{The part with $u\log u-uv$.} Since
$\frac{\dd}{\dd t}(u\log u)=(1+\log u)u_t$ and $Q=\log u-v$, we have
\[
 \frac{\dd}{\dd t}\int\phi(u\log u-uv)
 =\int\phi(1+Q)u_t-\int\phi uv_t .
\]
\item \emph{The part with $\tfrac12(|\nabla v|^2+\varrho v^2)$.} We integrate by
parts, use $\partial_\nu v=0$ and insert the signal equation in the form
$-\Delta v+\varrho v=u-\varepsilon v_t$. This gives
\begin{align*}
 \frac{\dd}{\dd t}\int\frac{\phi}{2}(|\nabla v|^2+\varrho v^2)
 &=\int\phi(-\Delta v+\varrho v)v_t-\int v_t\nabla v\cdot\nabla\phi\\
 &=\int\phi uv_t-\varepsilon\int\phi v_t^2-\int v_t\nabla v\cdot\nabla\phi .
\end{align*}
\item \emph{The remaining term $\int\phi(1+Q)u_t$.} The first equation can be
written as $u_t=\nabla\cdot(u\nabla Q)$, and the flux
$u\nabla Q=\nabla u-u\nabla v$ has zero normal component on $\partial\Omega$.
Thus an integration by parts gives
\[
 \int\phi(1+Q)u_t
 =-\int\phi u|\nabla Q|^2-\int(1+Q)u\nabla Q\cdot\nabla\phi .
\]
\end{enumerate}
If we add these identities, the terms $\int\phi uv_t$ cancel and we get the
formula for $\mathcal H_{\varrho,\phi}'$.
\newpar
\emph{The idea of the following argument.} Let us write $m_*=8\pi$ for an interior point $q$ and $m_*=4\pi$ for a boundary point $q$, and let $M(t)=\int\phi u(t)$ be the localized mass. We want to show that $\lim_{t\uparrow T}M(t)\ge m_*$. If this limit were smaller than $m_*$, then the localized energy would give us a bound for $\int\phi|\nabla v|^2$ and after this a bound for the entropy of $u$ near $q$. By the local entropy criterion $q$ would not be a blow-up point. In the following $C$ denotes constants which do not depend on $t\in(t_0,T)$ and which can change from line to line.
\newpar
\emph{An upper bound for the localized energy.} The first two terms in the formula for $\mathcal H_{\varrho,\phi}'$ are nonpositive. The integrand of the last term vanishes outside of $\supp\nabla\phi$, and this set lies in a regular annulus. As we have just shown, $u$, $\log u$, $\nabla u$, $v$, $\nabla v$ and $v_t$ are bounded there for $t_0<t<T$. Since $u\ge c>0$ on this annulus, $Q=\log u-v$ and $\nabla Q=\nabla u/u-\nabla v$ are bounded there, too. Therefore we have $\mathcal H_{\varrho,\phi}'\le C$, and an integration gives
\[
 \mathcal H_{\varrho,\phi}(t)\le\mathcal H_{\varrho,\phi}(t_0)+C(T-t_0)\le C
 \qquad(t_0<t<T).
\]
\newpar
\emph{The localized mass has a limit.} Since $u_t=\nabla\cdot(u\nabla Q)$ and $u\nabla Q$ has zero normal component on $\partial\Omega$, we get
\[
 M'(t)=\int\phi u_t=-\int u\nabla Q\cdot\nabla\phi .
\]
For the same reason as above the right-hand side is bounded for $t_0<t<T$. Thus $M$ is Lipschitz continuous on $(t_0,T)$, and the limit $\lim_{t\uparrow T}M(t)$ exists.
\newpar
\emph{An exponential estimate for $v$.} We want to show that for every $a>0$ there is a constant $C_{a,\phi}$ such that
\[
 \log\int\phi e^{av}\le C_{a,\phi}+\frac{a^2}{2m_*}\int\phi|\nabla v|^2
 \qquad\text{for all }t_0<t<T
\]
(compare \cite[Lemma~5.3, (46)--(47)]{NSS00}). We do this in four steps.
\begin{enumerate}[label=(\arabic*)]
\item \emph{An estimate on a disc.} For a disc $D$ let $H^1_0(D)$ be the Sobolev space of functions with zero trace on $\partial D$, and let $E_g=\int_D|\nabla g|^2$. By the inequality of Moser and Trudinger \cite{Mo71} there is a constant $C_D$ such that
\[
 \int_D\exp\Big(\frac{4\pi g^2}{E_g}\Big)\le C_D
 \qquad\text{for all }g\in H^1_0(D)\text{ with }E_g>0 .
\]
Young's inequality gives $g\le4\pi g^2/E_g+E_g/(16\pi)$. If we apply the exponential function and integrate over $D$, we get
\[
 \log\int_De^g\le\log C_D+\frac{E_g}{16\pi}.
\]
For $E_g=0$ we have $g=0$, and this also holds if we take $C_D\ge|D|$.
\item \emph{Separation of the annulus.} Let $U=\{x\in\Ob:\ \phi(x)=1\}$. The set $\{0<\phi<1\}$ lies in a regular annulus, on which $v$ and $\nabla v$ are bounded for $t_0<t<T$. Since $\phi v=v$ on $U$, $\nabla(\phi v)=\phi\nabla v+v\nabla\phi$ and $\phi^2\le\phi$, we get
\[
 \int\phi e^{av}\le\int_Ue^{a\phi v}+C
 \qquad\text{and}\qquad
 \int|\nabla(\phi v)|^2\le\int\phi|\nabla v|^2+C .
\]
\item \emph{The choice of $D$ and $g$.} Now we choose a disc $D$ and a nonnegative function $g\in H^1_0(D)$ such that
\[
 \int_Ue^{a\phi v}\le C\int_De^g
 \qquad\text{and}\qquad
 E_g\le\frac{8\pi a^2}{m_*}\int\phi|\nabla v|^2+C .
\]
For $q\in\Omega$ let $D\subset\Omega$ be a disc which contains the support of $\phi$, and let $g=a\phi v$. Then the first inequality is clear, and the second one follows from (2), since $E_g=a^2\int|\nabla(\phi v)|^2$ and $m_*=8\pi$.
\newpar
For $q\in\partial\Omega$ we use a conformal chart $X$ as in Section~\ref{sec:proof}, which maps a neighbourhood of $q$ in $\Ob$ onto the half disc $D\cap\{y_2\ge0\}$ and the boundary near $q$ into the line $y_2=0$. We choose the support of $\phi$ in this neighbourhood. Let $g$ be the function $a\phi v$ in the coordinates $y=X(x)$, extended evenly across the line $y_2=0$ to the full disc $D$. The first inequality holds, since the Jacobian of $X^{-1}$ is bounded. The Dirichlet integral does not change under a conformal map, and both halves of $D$ give the same contribution. Thus $E_g=2a^2\int|\nabla(\phi v)|^2$, and because of $m_*=4\pi$ the second inequality follows again from (2). The additional factor $2$ is the reason why $m_*$ is only half as large at the boundary.
\item \emph{Conclusion.} Since $g\ge0$, we have $\int_De^g\ge|D|$. Therefore the additive constant in (2) can be absorbed, which gives $\int\phi e^{av}\le C\int_De^g$. If we take the logarithm and use (1) and (3), we get
\[
 \log\int\phi e^{av}\le C+\frac{E_g}{16\pi}
 \le C_{a,\phi}+\frac{a^2}{2m_*}\int\phi|\nabla v|^2 .
\]
\end{enumerate}
\newpar
\emph{A lower bound for the localized energy.} We have $M=M(t)>0$, and $\dd\omega=\phi u\dd x/M$ is a probability measure. Jensen's inequality for the logarithm applied to $e^v/u$ gives us
\[
 \frac1M\int\phi(uv-u\log u)
 =\int\log(e^v/u)\dd\omega\le\log\int(e^v/u)\dd\omega
 =\log\int\phi e^v-\log M .
\]
Multiplying this by $-M$ gives
\[
 \int\phi(u\log u-uv)\ge M\log M-M\log\int\phi e^v .
\]
Let us write $E_\phi=\int\phi|\nabla v|^2$. Since the term with $\varrho v^2$ in the localized energy is nonnegative, the exponential estimate with $a=1$ gives
\[
 \mathcal H_{\varrho,\phi}
 \ge\frac12E_\phi+M\log M-M\Big(C_{1,\phi}+\frac{E_\phi}{2m_*}\Big)
 \ge\frac12\Big(1-\frac M{m_*}\Big)E_\phi-C .
\]
In the last step we have used that $0<M\le\lambda$ and $M\log M\ge-1/e$.
\newpar
\emph{The mass near $q$ is at least $m_*$.} Let us suppose that $\lim_{t\uparrow T}M(t)<m_*$. Then there is a number $d>0$ such that $1-M(t)/m_*\ge d$ for all times close to $T$. For these times we get three bounds one after the other:
\begin{enumerate}[label=(\arabic*)]
\item The upper and the lower bound for the localized energy give $\tfrac d2E_\phi\le C$. Thus $E_\phi$ is bounded.
\item The exponential estimate with $a=2$ gives $\log\int\phi e^{2v}\le C_{2,\phi}+2E_\phi/m_*$. Therefore $\int\phi e^{2v}$ is bounded.
\item Young's inequality $\alpha\beta\le\alpha\log\alpha+e^{\beta-1}$ with $\alpha=u$ and $\beta=2v$ gives $uv\le\tfrac12u\log u+\tfrac1{2e}e^{2v}$. If we insert this into the localized energy and omit the nonnegative terms with $|\nabla v|^2$ and $v^2$, we get
\[
 \frac12\int\phi u\log u
 \le\mathcal H_{\varrho,\phi}(t)+\frac1{2e}\int\phi e^{2v}\le C .
\]
\end{enumerate}
Since $u\log u+e^{-1}\ge0$ and $\phi=1$ near $q$, the last estimate shows that $\int_P(u\log u+e^{-1})$ is bounded for a patch $P$ of $q$. By the local entropy criterion we have $q\notin\B$, which is a contradiction. Therefore every such cutoff function satisfies $\lim_{t\uparrow T}\int\phi u(t)\ge m_*$.
\newpar
\emph{The weak convergence near $q$.} Now we can prove (a). Since $q$ is isolated, we can choose $0<R<1$ such that the annuli $\{x\in\Ob:\ r\le|x-q|\le R\}$ are regular for all $0<r<R$. Furthermore, we choose $R$ so small that $B_R(q)\subset\Omega$ for an interior point $q$, resp. that $\Ob\cap B_R(q)$ lies in the conformal chart for a boundary point $q$. As we have seen above, $u(\cdot,t)$ converges to $f$ uniformly on each of these annuli as $t\uparrow T$. Thus
\[
 \int_{\Omega\cap\{r<|x-q|<R\}}f=\lim_{t\uparrow T}\int_{\Omega\cap\{r<|x-q|<R\}}u(t)\le\lambda
 \qquad(0<r<R),
\]
and for $r\downarrow0$ we get $\int_{\Omega\cap B_R(q)}f\le\lambda$. This shows that $f$ is integrable on $\Omega\cap B_R(q)$.
\newpar
\emph{The mass $m(q)$.} For $0<r<R/2$ let $\phi_r$ be a smooth function with $0\le\phi_r\le1$, $\phi_r=1$ on $B_r(q)$ and $\phi_r=0$ outside of $B_{2r}(q)$. In the identities for the localized free energy and for the localized mass we have only used that the fluxes of $u$ and $v$ vanish on the boundary. Thus we do not need a boundary condition for $\phi_r$, also for $q\in\partial\Omega$. Therefore the limit of $\int\phi_ru(t)$ as $t\uparrow T$ exists and is at least $m_*$. We define
\[
 m(q)=\lim_{t\uparrow T}\int\phi_ru(t)-\int\phi_rf .
\]
This number does not depend on $r$. To see this we take two radii $r$ and $r'$. The difference $\phi_r-\phi_{r'}$ vanishes near $q$ and outside of a regular annulus. On this annulus $u(t)$ converges uniformly to $f$, and therefore
\[
 \lim_{t\uparrow T}\int(\phi_r-\phi_{r'})u(t)=\int(\phi_r-\phi_{r'})f .
\]
Since the first term in the definition of $m(q)$ is at least $m_*$, we have
\[
 m(q)\ge m_*-\int_{\Omega\cap B_{2r}(q)}f\qquad\text{for all }0<r<R/2 .
\]
The last integral tends to zero as $r\downarrow0$, because $f$ is integrable. Thus $m(q)\ge m_*$, i.e. $m(q)\ge\Mi$ for $q\in\Omega$ and $m(q)\ge\Mb$ for $q\in\partial\Omega$.
\newpar
\emph{Test functions.} Let $\psi$ be a bounded continuous function on $\Ob\cap B_R(q)$. All integrals in the following are integrals over $\Omega\cap B_R(q)$. For $0<r<R/2$ we split
\[
 \int\psi u(t)=\psi(q)\int\phi_ru(t)+\int(1-\phi_r)\psi u(t)
   +\int\phi_r(\psi-\psi(q))u(t) .
\]
By the definition of $m(q)$ the first term converges to $\psi(q)\big(m(q)+\int\phi_rf\big)$ as $t\uparrow T$. The function $(1-\phi_r)\psi$ vanishes on $B_r(q)$, and $u(t)$ converges uniformly to $f$ on the remaining annulus. Thus the second term converges to $\int(1-\phi_r)\psi f$. The absolute value of the third term is at most $\lambda\varpi(r)$, where $\varpi(r)$ denotes the supremum of $|\psi-\psi(q)|$ on $\Ob\cap B_{2r}(q)$. The sum of the first two limits is
\[
 m(q)\psi(q)+\int\psi f-\int\phi_r(\psi-\psi(q))f ,
\]
and here the last integral is also at most $\lambda\varpi(r)$ in absolute value. Therefore we get
\[
 \limsup_{t\uparrow T}\left|\int\psi u(t)-m(q)\psi(q)-\int\psi f\right|
 \le2\lambda\,\varpi(r)\qquad\text{for all }0<r<R/2 .
\]
Since $\psi$ is continuous at $q$, we have $\varpi(r)\to0$ as $r\downarrow0$. Thus $u(t)\dd x$ converges weakly to $m(q)\delta_q+f\dd x$ on $\Ob\cap B_R(q)$, which proves (a). This completes step (IV) and thus the proof of Proposition~\ref{prop:NSS}.

\begin{lemma}[Lower bounds for the free energy]\label{lem:W}
Assume $\varrho>0$. Let $u\ge0$ have mass $\lambda>0$ and finite entropy $\int_\Omega u\log u<\infty$. For $v\in H^1(\Omega)$ put $w=v-\bar v$ and define
\[
 I_\Omega(\lambda,w)=\frac12\int_\Omega|\nabla w|^2\dd x-\lambda\log\Big(\frac1{|\Omega|}\int_\Omega e^w\dd x\Big).
\]
Then
\begin{equation}\label{eq:Wlower}
 \mathcal H_{\varrho}(u,v)\ge\lambda\log\frac{\lambda}{|\Omega|}+I_\Omega(\lambda,w)-\frac{\lambda^2}{2\varrho|\Omega|}.
\end{equation}
The energy is bounded below in the following cases.
\begin{enumerate}[label=(\alph*)]
\item $\lambda\le\Mb$.
\item $\Omega=B$, $\lambda=\Mi$, and $v$ is even, meaning $v(-x)=v(x)$.
\item $\Omega=B$, $\lambda=\Mi$, and $v$ is $R_{2\pi/n}$-invariant with $n\ge3$.
\end{enumerate}
\end{lemma}

\begin{proof}
Let us write $A=|\Omega|$. First we prove \eqref{eq:Wlower} in four steps. After this we show the lower bounds in the cases (a)--(c).
\newpar
\emph{Step 1: All integrals are finite.} The Moser--Trudinger inequality \cite{CY88} for functions with mean value zero, applied to $w$ and $-w$, gives $\int(e^w+e^{-w})<\infty$. Since $v=w+\bar v$, we have $e^{|v|}\le e^{|\bar v|}(e^w+e^{-w})$, and this function is integrable, too. Now Young's inequality $\alpha\beta\le\alpha\log\alpha-\alpha+e^\beta$ with $\alpha=u$ and $\beta=|v|$ gives
\[
 \int_\Omega|uv|\le\int_\Omega u\log u-\lambda+\int_\Omega e^{|v|}<\infty .
\]
Thus $\mathcal H_{\varrho}(u,v)$ is well defined.
\newpar
\emph{Step 2: We separate the mean value of $v$.} Since $\int u=\lambda$ and $\int w=0$, we have
\[
 \int uv=\int uw+\lambda\bar v,\qquad \int v^2=\int w^2+A\bar v^2,\qquad \nabla v=\nabla w .
\]
Inserting this into the energy we see that
\[
 \mathcal H_{\varrho}(u,v)
 =\Big(\int u\log u-\int uw\Big)+\frac12\int|\nabla w|^2+\frac{\varrho}{2}\int w^2
  +\Big(\frac{\varrho A}{2}\bar v^2-\lambda\bar v\Big).
\]
The third term is nonnegative. Let us now estimate the two terms in brackets from below.
\newpar
\emph{Step 3: The two terms in brackets.} For the first one we put $p=u/\lambda$ and $g=e^w/\int e^w$. Both functions are probability densities on $\Omega$. For $s\ge0$ we have $s\log s-s+1\ge0$. If we take $s=p/g$, multiply by $g$ and integrate, we get Gibbs' inequality $\int p\log(p/g)\ge0$. Written in terms of $u$ and $w$ this is
\[
 0\le\lambda\int p\log(p/g)
   =\int u\log u-\lambda\log\lambda-\int uw+\lambda\log\int e^w ,
\]
and therefore
\[
 \int u\log u-\int uw\ge\lambda\log\lambda-\lambda\log\int e^w
 =\lambda\log\frac{\lambda}{A}-\lambda\log\Big(\frac1A\int e^w\Big).
\]
For the second one we complete the square and get
\[
 \frac{\varrho A}{2}\bar v^2-\lambda\bar v
 =\frac{\varrho A}{2}\Big(\bar v-\frac{\lambda}{\varrho A}\Big)^2-\frac{\lambda^2}{2\varrho A}
 \ge-\frac{\lambda^2}{2\varrho A}.
\]
\newpar
\emph{Step 4: Conclusion.} The formula of Step 2 and these two estimates give us
\[
 \mathcal H_{\varrho}(u,v)\ge\lambda\log\frac{\lambda}{A}
  +\underbrace{\frac12\int|\nabla w|^2-\lambda\log\Big(\frac1A\int e^w\Big)}_{=I_\Omega(\lambda,w)}
  -\frac{\lambda^2}{2\varrho A},
\]
which is \eqref{eq:Wlower}. The first and the last term on the right-hand side do not depend on $u$ and $v$. Thus for (a)--(c) it only remains to show that $I_\Omega(\lambda,w)$ is bounded from below by a constant which does not depend on $w$.
\newpar
\emph{Proof of (a).} The logarithmic Moser--Trudinger inequality for functions with mean value zero on a smooth planar domain states that there is a constant $C_\Omega\ge0$ such that
\[
 \log\Big(\frac1A\int e^w\Big)\le\frac1{8\pi}\int|\nabla w|^2+C_\Omega
\]
(see \cite{CY88}, \cite[Lemma~5.3]{NSS00}). Therefore for $0<\lambda\le4\pi$ we have
\[
 I_\Omega(\lambda,w)\ge\Big(\frac12-\frac{\lambda}{8\pi}\Big)\int|\nabla w|^2-\lambda C_\Omega
 \ge-\lambda C_\Omega .
\]
For $\lambda=4\pi$ the coefficient of the gradient term is equal to zero, but the lower bound remains finite.
\newpar
\emph{Proof of (b) and (c): the idea.} For $\lambda=8\pi$ the coefficient $1/(8\pi)$ in the inequality above is too large by the factor two. If $w$ is symmetric, we can apply the inequality of Chang and Yang on a sector of the disc instead of the whole disc, and this improves the coefficient. To be precise, let $n\ge2$ and let $w\in H^1(B)$ be invariant under the rotation $R_{2\pi/n}$ with $\int_Bw=0$. We show that there is a constant $C_n$, which only depends on $n$, such that
\[
 I_B(8\pi,w)\ge-C_n .\tag{$*$}
\]
For $n=2$ this is (b), since $v$ is even if and only if it is invariant under $R_\pi$, and for $n\ge3$ it is (c). (A bound of this kind with positive degradation has been shown with help of the same inequality in \cite[Proposition~4.7(a)]{WWY19}. For the functional $I_B$ on the disc see also \cite{HL11}, and for symmetric functions on closed surfaces see \cite{FY20}.)
\newpar
\emph{Proof of \textup{($*$)}.}
\begin{enumerate}[label=(\arabic*)]
\item \emph{Reduction to functions with reflection symmetry.} Let $Z=\int_Be^w$ and let $\Sigma_\beta$ be the sector of all points $(r\cos t,r\sin t)$ with $0<r<1$ and $\beta<t<\beta+\pi/n$. The sectors $\Sigma_\beta$ and $\Sigma_{\beta+\pi/n}$ together form a sector with the angle $2\pi/n$. Since $w$ is invariant under $R_{2\pi/n}$, we have
\[
 \int_{\Sigma_\beta}e^w+\int_{\Sigma_{\beta+\pi/n}}e^w=\frac Zn\qquad\text{for all }\beta\in\R .
\]
The first integral is continuous in $\beta$, and if we replace $\beta$ by $\beta+\pi/n$, the two integrals are interchanged. Therefore we can choose $\beta$ such that both integrals are equal to $Z/(2n)$. Now we take the restriction of $w$ to $\Sigma_\beta$ and extend it to the whole disc by reflections across the boundary rays of the sectors. This is possible, since the disc consists of $2n$ such sectors. Thus we get a function $W_1\in H^1(B)$, and in the same way we get $W_2\in H^1(B)$ from the restriction of $w$ to $\Sigma_{\beta+\pi/n}$. By construction we have $\int_Be^{W_1}=\int_Be^{W_2}=Z$. Furthermore, the mean value of $\int_B|\nabla W_1|^2$ and $\int_B|\nabla W_2|^2$ is $\int_B|\nabla w|^2$, and the mean value of $\int_BW_1$ and $\int_BW_2$ is $\int_Bw=0$. For $V_j=W_j-\frac1\pi\int_BW_j$ this gives
\[
 I_B(8\pi,w)=\frac12\big(I_B(8\pi,V_1)+I_B(8\pi,V_2)\big).
\]
Therefore it is sufficient to prove ($*$) for $V=V_1$ and $V=V_2$.
\item \emph{The inequality on a sector.} Let $\Sigma$ be one of the $2n$ sectors which belong to $V$. Since $V$ has the same integral over each of them, we have $\int_\Sigma V=0$. The interior angles of $\Sigma$ are $\pi/n$ at the origin and $\pi/2$ at the two other vertices. Thus the smallest interior angle is $\pi/n$, and the inequality of Chang and Yang \cite[Proposition~2.3]{CY88} for domains with corners gives
\[
 \int_\Sigma\exp\Big(\frac{2\pi}n\,\frac{V^2}{D_V}\Big)\le C_n,\qquad D_V=\int_\Sigma|\nabla V|^2 ,
\]
if $V$ is not constant. By Young's inequality we have $V\le\frac{2\pi}n\frac{V^2}{D_V}+\frac{n}{8\pi}D_V$. Therefore
\[
 \log\int_\Sigma e^V\le\frac n{8\pi}\int_\Sigma|\nabla V|^2+\log C_n ,
\]
and for $V=0$ this is also true if $C_n\ge|\Sigma|$.
\item \emph{Conclusion.} We have $\int_B|\nabla V|^2=2n\int_\Sigma|\nabla V|^2$ and $\int_Be^V=2n\int_\Sigma e^V$. Thus we get
\[
 I_B(8\pi,V)=n\int_\Sigma|\nabla V|^2-8\pi\log\Big(\frac{2n}\pi\int_\Sigma e^V\Big)
 \ge-8\pi\log\frac{2nC_n}\pi ,
\]
since the two terms with the gradient cancel exactly. This proves ($*$) with a new constant $C_n$.\qedhere
\end{enumerate}
\end{proof}

\section{Proofs of the corollaries}\label{sec:corollaries}

\begin{proof}[Proof of Corollary~\ref{cor:strict}]
Let us write $T=T_{\max}$. We prove the corollary in four steps.
\begin{enumerate}[label=(\arabic*)]
\item \emph{The set $\B$ is finite.} Let us suppose that $\B$ is infinite. Since
$\Ob$ is compact and $\B$ is closed, $\B$ then has an accumulation point
$q\in\B$. Thus every annulus $\{0<|x-q|<R\}$ contains a point of $\B$, and $q$
is not isolated. This contradicts Proposition~\ref{prop:NSS}(b).
\item \emph{The residual density $f$.} Every point of $\Ob\setminus\B$ has a
neighbourhood in which $u$ is bounded up to the time $T$. Therefore the local
parabolic estimates of Section~\ref{sec:prelim} (compare
\cite[Lemma~5.1]{NSS00}) show that the limit
\[
 f(x)=\lim_{t\uparrow T}u(x,t)
\]
exists for every $x\in\Ob\setminus\B$, and that the convergence is uniform on
every compact subset $K$ of $\Ob\setminus\B$. (For this only the steps (1) and
(2) of these estimates are needed. They use the local drift bound of
Section~\ref{sec:proof}, which we have also shown for $\varepsilon=0$.) Thus $f$ is nonnegative and
continuous on $\Ob\setminus\B$, and we have
\[
 \int_Kf=\lim_{t\uparrow T}\int_Ku(t)\le\lambda .
\]
If we let these compact sets $K$ increase to $\Ob\setminus\B$, we get
$\int_\Omega f\le\lambda$ and thus $f\in L^1(\Omega)$.
\item \emph{The weak convergence.} Let $\B=\{q_1,\dots,q_N\}$. We choose $R>0$ so
small that the balls $B_R(q_j)$ are disjoint and that
Proposition~\ref{prop:NSS}(a) holds on each set $\Ob\cap B_R(q_j)$. The function
$f$ in this proposition is the same as in (2), since both are the pointwise limit
of $u(\cdot,t)$. Let $\chi_j$ be continuous functions with compact support in
$B_R(q_j)$, $0\le\chi_j\le1$ and $\chi_j=1$ on $B_{R/2}(q_j)$. We put
$\chi_0=1-\sum_{j=1}^N\chi_j$. For $\psi\in C(\Ob)$ we split
\[
 \int_\Omega\psi u(t)=\int_\Omega\chi_0\psi u(t)
   +\sum_{j=1}^N\int_\Omega\chi_j\psi u(t) .
\]
The function $\chi_0$ vanishes on the balls $B_{R/2}(q_j)$. Thus $u(t)$ converges
uniformly to $f$ on the support of $\chi_0$, and the first integral converges to
$\int_\Omega\chi_0\psi f$. By Proposition~\ref{prop:NSS}(a) the other integrals
converge to $m(q_j)\psi(q_j)+\int_\Omega\chi_j\psi f$. Adding these limits we get
\[
 \lim_{t\uparrow T}\int_\Omega\psi u(t)
 =\sum_{q\in\B}m(q)\psi(q)+\int_\Omega\psi f
 \qquad\text{for all }\psi\in C(\Ob),
\]
which is the asserted weak convergence. For $\psi=1$ the conservation of mass
gives
\[
 \lambda=\sum_{q\in\B}m(q)+\int_\Omega f .
\]
\item \emph{The strict inequality.} Since $\B$ is finite, there is a point
$x_0\in\Omega\setminus\B$. By Theorem~\ref{thm:main} there are a disc
$D\subset\Omega\setminus\B$ around $x_0$ and a constant $c>0$ such that $u\ge c$
on $D$ for all times close to $T$. Letting $t\uparrow T$ we get $f\ge c$ on $D$.
Thus $f\not\equiv0$ and $\int_\Omega f\ge c|D|>0$ (see Figure~\ref{fig:mass}).
By Proposition~\ref{prop:NSS}(a) we have $m(q)\ge\Mi$ for $q\in\Omega$ and
$m(q)\ge\Mb$ for $q\in\partial\Omega$. Together with the last identity in (3)
this gives
\[
 \Mi\,\#(\B\cap\Omega)+\Mb\,\#(\B\cap\partial\Omega)
 \le\sum_{q\in\B}m(q)=\lambda-\int_\Omega f
 \le\lambda-c|D|<\lambda .\qedhere
\]
\end{enumerate}
\end{proof}

\begin{proof}[Proof of Corollary~\ref{cor:orbitbudget}]
\emph{The number of blow-up points.} By Corollary~\ref{cor:strict} we have
$\Mi N_i+\Mb N_b<\lambda$. Since $\Mi=2\Mb$, division by $\Mb$ gives
\[
 2N_i+N_b<\frac{\lambda}{\Mb}.
\]
The left-hand side is an integer. The largest integer which is strictly less than
a real number $s$ is $\lceil s\rceil-1$ (for example, this is $2$ for $s=2.5$ and
$1$ for $s=2$). Thus the asserted bound follows. If $\Mb<\lambda\le\Mi$, we have
$1<\lambda/\Mb\le2$ and therefore $2N_i+N_b\le1$. Since $\B$ is not empty, this is
only possible for $N_i=0$ and $N_b=1$, i.e. $\B$ consists of a single boundary
point.
\newpar
\emph{The lower bound for $f$.} Let $A\subset\Ob\setminus\B$ be compact and let
$T=T_{\max}$. By Theorem~\ref{thm:main} for every $x\in A$ there are $R_x>0$ and
$c_x>0$ such that $u\ge c_x$ on $(\Omega\cap B_{R_x}(x))\times(T-R_x^2,T)$.
Letting $t\uparrow T$ we get $f\ge c_x$ on $\Omega\cap B_{R_x}(x)$. Since $f$ is
continuous on $\Ob\setminus\B$, this also holds at the points of
$\partial\Omega\setminus\B$ in this ball. As $A$ is compact, finitely many of
these balls cover $A$, and the smallest of the corresponding constants $c_x$ is a
positive lower bound for $f$ on $A$.
\newpar
\emph{Symmetric solutions.} Let $g\in \mathsf G$ and put $u_g(x,t)=u(gx,t)$ and
$v_g(x,t)=v(gx,t)$. Since $g$ is an isometry which maps $\Omega$ onto itself,
$(u_g,v_g)$ is again a solution of \eqref{eq:KS}, and it has the same initial data
as $(u,v)$. (For $\varepsilon=0$ only $u_0$ is prescribed, since $v(t)$ is
determined by $u(t)$.) The uniqueness of the solution gives
\[
 u(gx,t)=u(x,t)\qquad\text{for all }g\in \mathsf G .
\]
This has two consequences. First, if $u(x_k,t_k)\to\infty$ for a sequence
$x_k\to x$, then also $u(gx_k,t_k)\to\infty$ and $gx_k\to gx$. Therefore $q\in\B$
implies $\mathsf Gq\subset\B$. Second, for every $\psi\in C(\Ob)$ the change of variables
$y=gx$ gives
\[
 \int_\Omega\psi(gx)u(x,t)\dd x=\int_\Omega\psi(y)u(y,t)\dd y .
\]
For $t\uparrow T_{\max}$ we see that the limiting measure $\mu$ is also invariant
under $\mathsf G$. Thus all points of the orbit $\mathsf Gq$ have the same mass $m(q)$.
\newpar
Now let $q\in\B$. Since $g$ maps $\Omega$ onto $\Omega$ and $\partial\Omega$ onto
$\partial\Omega$, the points of $\mathsf Gq$ are either all interior points or all
boundary points. Let $m_*=\Mi$ in the first case and $m_*=\Mb$ in the second
case. Then $m(q)\ge m_*$ by Corollary~\ref{cor:strict}, and the definition of
$\lambda_{\mathsf G}$ gives
\[
 \lambda_{\mathsf G}\le m_*\,\#(\mathsf Gq)\le m(q)\,\#(\mathsf Gq)=\mu(\mathsf Gq)\le\mu(\B)<\lambda .
\]
This shows that $\lambda_{\mathsf G}<\lambda$ is necessary for a blow-up in finite time under the
hypotheses of Corollary~\ref{cor:strict}. In other words, if $\lambda\le\lambda_{\mathsf G}$
and if these hypotheses hold at a finite maximal time, we get a contradiction.
Therefore $T_{\max}=\infty$ in this case.\end{proof}

\begin{proof}[Proof of Corollary~\ref{cor:fourfold}]
\emph{The possible blow-up sets.} As in the proof of Corollary~\ref{cor:orbitbudget} the uniqueness of the solution shows that $\B$ and the limiting measure $\mu$ are invariant under the quarter-turn $R$. The orbit of a point $x\ne0$ consists of four points, which are either all interior points or all boundary points. We put $\iota=1$ if $0\in\B$ and $\iota=0$ otherwise. Let $k$ be the number of the orbits of interior points $x\ne0$ in $\B$ and $\ell$ the number of the orbits of boundary points in $\B$. Then $\B$ consists of $\iota+4k$ interior points and $4\ell$ boundary points. Since $4\Mi=8\Mb$, Corollary~\ref{cor:strict} gives
\begin{equation}\label{eq:fourfold-budget}
\Mi \iota+8\Mb k+4\Mb\ell<\lambda\le6\Mb.
\end{equation}
Dividing by $\Mi=2\Mb$ we get $\iota+4k+2\ell<3$. Therefore $k=0$ and $\iota+2\ell\le2$. Since $\B$ is not empty, there are only two possibilities, namely $\iota=1$, $\ell=0$, i.e. $\B=\{0\}$, and $\iota=0$, $\ell=1$, i.e. $\B$ consists of the four points of one boundary orbit. Let us remark that the center together with one boundary orbit would require $\Mi+4\Mb=6\Mb$. This is excluded also for $\lambda=6\Mb$, since the inequality is strict.
\newpar
For $\lambda=4\Mb$ we get in the same way $\iota+4k+2\ell<2$. Thus $k=\ell=0$ and $\B=\{0\}$.
\newpar
\emph{The sufficient condition.} Let $4\Mb<\lambda\le6\Mb$ and let us suppose that \eqref{eq:centre-exclusion} holds for some $r\in(0,1)$, but that $0\in\B$. We choose a continuous function $0\le\psi\le1$ with $\psi(0)=1$ and support in $B_r(0)$. Since $\mu(\{0\})=m(0)\ge\Mi$, the weak convergence gives
\[
\limsup_{t\uparrow T_{\max}}\int_{B_r(0)}u\dd x
 \ge\lim_{t\uparrow T_{\max}}\int_B\psi u\dd x=\int_{\overline B}\psi\dd\mu
 \ge\mu(\{0\})\ge\Mi .
\]
This contradicts \eqref{eq:centre-exclusion}. Thus $0\notin\B$, and $\B$ consists of four boundary points.
\newpar
\emph{The masses.} Let $\B=\{p,Rp,R^2p,R^3p\}$ with $p\in\partial B$. Since $\mu$ is invariant under $R$, the four points carry the same mass $m$. Thus \eqref{eq:fourfold-mass} is the decomposition of $\mu$ from Corollary~\ref{cor:strict} together with the conservation of mass. We write the second identity in \eqref{eq:fourfold-mass} as
\[
 4(m-\Mb)+\lambda_f=\delta .
\]
By Corollary~\ref{cor:strict} we have $m\ge\Mb$ and $\lambda_f>0$. The first inequality gives $\lambda_f\le\delta$, and the second one gives $m-\Mb=\tfrac14(\delta-\lambda_f)<\delta/4$. This proves \eqref{eq:fourfold-bounds}.
\newpar
\emph{The exact masses for $\varepsilon=0$ and $\varrho>0$.} Let us remark that in \cite[(14)]{OSS07} the point masses for this system are stated to be exactly equal to $8\pi$ resp.\ $4\pi$. Here we give a proof which uses the blow-up analysis of \cite{CLW25}. We will show that in this case the mass $m(q)$ of every boundary blow-up point $q$ is a multiple of $4\pi$. Then \eqref{eq:fourfold-exact} follows: Since $0<\delta\le2\Mb$, \eqref{eq:fourfold-bounds} gives $\Mb\le m<\tfrac32\Mb$, and the only multiple of $4\pi=\Mb$ in this interval is $\Mb$. Thus $m=4\pi$, and \eqref{eq:fourfold-mass} gives $\lambda_f=\delta$.
\newpar
To determine $m(q)$ we use a result of Chen, Li and Wang \cite[Theorem~10.1]{CLW25}, which they derive from their interior blow-up analysis by even reflection across the flattened boundary \cite[Section~10]{CLW25}. It describes the limits of the rescaled densities $a^2u(q+az,T_{\max}-a^2)$ as $a\downarrow0$, i.e. the density at times before $T_{\max}$, whereas $m(q)$ is defined by the limiting measure at the time $T_{\max}$. Therefore we have to compare the mass near $q$ at these times. By the change of variables in Section~\ref{sec:intro}, which does not change the masses, we may assume that $\varrho=1$. The comparison consists of three steps.
\begin{enumerate}[label=(\arabic*)]
\item \emph{The mass near $q$ changes only slowly.} We take a conformal boundary chart $X$ with $X(q)=0$ such that $DX(q)$ is orthogonal. Let $\chi\in C_c^\infty(B_2(0))$ be radial with $0\le\chi\le1$ and $\chi=1$ on $B_1(0)$. For small $r>0$ we put $h_r=\chi(X/r)$ and extend this function by zero. Since the normal derivative of a radial function vanishes on the straightened boundary $y_2=0$ and $X$ preserves angles, we have $\partial_\nu h_r=0$ on $\partial\Omega$. Furthermore, $\|h_r\|_{C^2}\le Cr^{-2}$. Let $G_1$ also denote the kernel of the resolvent, i.e. $v(x,t)=\int_\Omega G_1(x,y)u(y,t)\dd y$. We multiply the cell equation by $h_r$ and integrate by parts. This gives
\begin{align*}
 \frac{\dd}{\dd t}\int uh_r&=\int u\Delta h_r+\int u\nabla v\cdot\nabla h_r\\
 &=\int u\Delta h_r+\iint u(x)u(y)\nabla h_r(x)\cdot\nabla_xG_1(x,y)\dd x\dd y .
\end{align*}
Since $G_1(x,y)=G_1(y,x)$, we can interchange $x$ and $y$ in the double integral and take the mean value of both expressions. Thus
\[
 \frac{\dd}{\dd t}\int uh_r=\int u\Delta h_r+
   \tfrac12\iint u(x)u(y)\mathcal K_{h_r}(x,y)\dd x\dd y
\]
with
\[
 \mathcal K_h(x,y)=\nabla h(x)\cdot\nabla_xG_1(x,y)
                +\nabla h(y)\cdot\nabla_yG_1(x,y).
\]
The gradients of $G_1$ are not bounded for $x\to y$, but $\mathcal K_h$ is bounded. The reason is that the two gradients have opposite signs there. For interior points the singular part of $G_1(x,y)$ is $-\frac1{2\pi}\log|x-y|$, and it contributes to $\mathcal K_h(x,y)$ the term
\[
 -\frac1{2\pi}\,\frac{(\nabla h(x)-\nabla h(y))\cdot(x-y)}{|x-y|^2},
\]
which is bounded by $C\|h\|_{C^2}$. Near the boundary one has to consider the reflected singularity, too, and there one uses that $\partial_\nu h=0$. The complete estimate $|\mathcal K_h|\le C\|h\|_{C^2}$ for functions with $\partial_\nu h=0$ is proved in \cite[Lemma~6]{SS01} and \cite[Lemma~3.1]{SS01b}. Since $\int u=\lambda$, we get
\[
 \left|\frac{\dd}{\dd t}\int uh_r\right|
 \le\lambda\|\Delta h_r\|_\infty+\tfrac12\lambda^2\|\mathcal K_{h_r}\|_\infty
 \le C(\lambda+\lambda^2)r^{-2}.
\]
\item \emph{Comparison of the times $t_j$ and $T_{\max}$.} Let $a_j\downarrow0$ and $t_j=T_{\max}-a_j^2$. For a fixed $L\ge1$ we take $r=La_j$ and integrate the last estimate over $(t_j,t)$. The function $h_{La_j}$ does not depend on $t$. Thus for $t\uparrow T_{\max}$ the weak convergence gives
\[
 \left|\int_{\Ob} h_{La_j}\dd\mu-\int h_{La_j}u(t_j)\dd x\right|
 \le C(\lambda+\lambda^2)\frac{T_{\max}-t_j}{(La_j)^2}
 =C(\lambda+\lambda^2)L^{-2}.
\]
\item \emph{The limit $j\to\infty$.} We have $h_{La_j}(q)=1$ for all $j$ and $h_{La_j}(x)\to0$ for all $x\ne q$. Since $\mu$ is a finite measure, the first integral converges to $\mu(\{q\})=m(q)$ by dominated convergence. In the second integral we put $z=(x-q)/a_j$ and $\Omega_j=(\Omega-q)/a_j$ and get
\[
 \int h_{La_j}u(t_j)\dd x=\int_{\Omega_j}h_{La_j}(q+a_jz)\,a_j^2u(q+a_jz,t_j)\dd z .
\]
Let $\mathbb H=\{z:z\cdot\nu(q)<0\}$ be the inward tangent half-plane. By \cite[Theorem~10.1]{CLW25} there is a subsequence along which the measures with the density $a_j^2u(q+a_jz,t_j)$ on $\Omega_j$ (and zero outside of $\Omega_j$) converge to a measure $\mu_{\mathrm{tan}}$ on $\overline{\mathbb H}$, if we test with continuous functions with compact support in $\R^2$. The measure $\mu_{\mathrm{tan}}$ consists of finitely many point masses, namely of size $8\pi$ in $\mathbb H$ and of size $4\pi$ on $\partial \mathbb H$. The test functions in our integral depend on $j$. Therefore we first show that they converge uniformly, i.e.
\[
 \sup_{z\in\Omega_j}\left|h_{La_j}(q+a_jz)-\chi\Big(\frac zL\Big)\right|\to 0\qquad(j\to\infty).
\]
Let us fix $\rho>0$ and let us first consider the points $z\in\Omega_j$ with $|z|\le\rho$. For large $j$ the points $q+a_jz$ lie in the domain of the chart $X$, and by the definition of $h_r$ we have
\[
 h_{La_j}(q+a_jz)=\chi\Big(\frac{X(q+a_jz)}{La_j}\Big).
\]
Since $X$ is smooth up to the boundary and $X(q)=0$, the Taylor expansion of $X$ at $q$ is given by
\[
 X(x)=DX(q)(x-q)+O(|x-q|^2)\qquad(x\to q).
\]
For $x=q+a_jz$ we have $x-q=a_jz$. If we insert this and divide by $a_j$, we get
\[
 \frac{X(q+a_jz)}{a_j}=DX(q)z+O(a_j|z|^2),
\]
where the constant in the last term depends neither on $j$ nor on $z$. For $|z|\le\rho$ this term is at most $C\rho^2a_j$. Since $\chi$ is Lipschitz continuous, we therefore have
\[
 \left|h_{La_j}(q+a_jz)-\chi\Big(\frac{DX(q)z}L\Big)\right|
 \le\|\nabla\chi\|_\infty\,\frac{C\rho^2a_j}L\to 0 .
\]
The matrix $DX(q)$ is orthogonal, so that $|DX(q)z|=|z|$. Since $\chi$ is radial, this gives $\chi(DX(q)z/L)=\chi(z/L)$. Thus the convergence is uniform for $|z|\le\rho$.
\newpar
Now let us consider the points $z$ with a large absolute value. If $h_{La_j}(q+a_jz)\ne0$, then $|X(q+a_jz)|<2La_j$, since $\chi$ has its support in $B_2(0)$. The inverse $X^{-1}$ is Lipschitz continuous near $0$ with a constant $C_X\ge1$, and $X^{-1}(0)=q$. Therefore
\[
 a_j|z|=\big|X^{-1}\big(X(q+a_jz)\big)-X^{-1}(0)\big|\le2C_XLa_j ,
\]
i.e. $|z|\le2C_XL$. For $|z|>2C_XL$ we also have $\chi(z/L)=0$, so that both functions vanish there. Thus it is sufficient to take $\rho=2C_XL$ above, and the uniform convergence is proved.
\newpar
All the measures have the mass $\lambda$. If we replace the test functions by $\chi(z/L)$, the error is therefore at most $\lambda$ times the supremum above, and it tends to zero. Since $\chi(z/L)$ is continuous with compact support and does not depend on $j$, we can now use the convergence of the measures to $\mu_{\mathrm{tan}}$. For $j\to\infty$ this gives
\[
 \left|m(q)-\int_{\overline{\mathbb H}}\chi(z/L)\dd\mu_{\mathrm{tan}}(z)\right|
       \le C(\lambda+\lambda^2)L^{-2}\qquad\text{for all }L\ge1 .
\]
\end{enumerate}
The subsequence and the measure $\mu_{\mathrm{tan}}$ do not depend on $L$. For $L\to\infty$ we have $\chi(z/L)\to1$, and the last estimate gives $m(q)=\mu_{\mathrm{tan}}(\overline{\mathbb H})$. Thus $m(q)$ is a finite sum of the masses $8\pi$ and $4\pi$, i.e. a multiple of $4\pi$.
\end{proof}

\begin{proof}[Proof of Corollary~\ref{cor:global}]
Let us suppose that $T_{\max}<\infty$. By the continuation criterion and the compactness of $\Ob$ we have $\B\ne\emptyset$.
\newpar
For $\varepsilon=0$ we can apply Corollary~\ref{cor:strict} directly. For
$\varepsilon>0$ both components of the solution have the same symmetries as the initial
data because of the uniqueness. In case (i) we use Lemma~\ref{lem:W}(a). In case (ii) the
signal is radially symmetric and thus even. Therefore (ii) and (iii) are both covered by part (b) of the
lemma. In case (iv) we use part (c), which also includes rotations of odd order.
We see that in every case the free energy is bounded from below by a constant which does not depend
on $t$, and we can apply Corollary~\ref{cor:strict}.
\newpar
Therefore we have $\mu(\B)<\lambda$, and the mass is at least $\Mi$ at each interior blow-up point and at least $\Mb$ at each boundary blow-up point. On the other hand, in each of the four cases we get $\mu(\B)\ge \lambda$:
\begin{enumerate}[label=(\roman*)]
\item Any point of $\B$ carries at least $\Mb=\lambda$.
\item The finite set $\B$ cannot contain a whole circle of positive
radius, and by radial invariance every noncentral point would generate
such a circle. Thus $\B=\{0\}$ and $\mu(\{0\})\ge\Mi=\lambda$.
\item The set $\B$ is invariant under $x\mapsto-x$. If it contains $0$, the mass there is at least $\Mi$. A pair of opposite interior points requires at least $4\Mb$, and a pair of opposite boundary points at least $\Mi$.
\item The set $\B$ is $R_{2\pi/n}$-invariant. If it contains the center, the mass there is at least $\Mi$. A boundary orbit requires at least $n\Mb>\Mi$, and an interior orbit away from the center at least $n\Mi$.
\end{enumerate}
This contradiction shows $T_{\max}=\infty$.
\end{proof}

\section{Remarks}\label{sec:remarks}

\begin{remark}[Mean-free variant]\label{rem:meanfree}
For $\varrho=0$ and $\varepsilon>0$ we integrate the signal equation
and use the Neumann condition. This gives $\varepsilon|\Omega|\bar v'(t)=\lambda$. Thus the mean value of the signal is
$\bar v(t)=\bar v(0)+\lambda t/(\varepsilon|\Omega|)$. The centered
signal $w=v-\bar v$ gives the same drift and satisfies
\[
 \varepsilon w_t=\Delta w+u-\lambda/|\Omega|,\qquad \int_\Omega w=0 .
\]
On the mean-zero space its energy is
$\mathcal H_0(u,w)=\int u\log u-\int uw+\tfrac12\int|\nabla w|^2$.
Let us again put $p=u/\lambda$ and $g=e^w/\int e^w$. Since $\int w=0$, Gibbs'
inequality $\int p\log(p/g)\ge0$ gives us
\[
 \mathcal H_0(u,w)=\lambda\log(\lambda/|\Omega|)+I_\Omega(\lambda,w)
     +\lambda\int p\log(p/g)
 \ge\lambda\log(\lambda/|\Omega|)+I_\Omega(\lambda,w).
\]
Therefore we can use the inequalities from the proof of Lemma~\ref{lem:W}. The
energy without subtracting the mean value is $\mathcal H_0(u,v)=\mathcal H_0(u,w)-\lambda\bar v(t)$.
Since the mean value is constant in space and $\int w_t=0$, we have
$\int v_t^2=\int w_t^2+|\Omega|(\bar v')^2$. The additional terms
in the energy identity cancel, since
$\varepsilon|\Omega|(\bar v')^2=\lambda\bar v'$. To be precise, we have
\begin{align*}
 \frac{\dd}{\dd t}\mathcal H_0(u,w)
 &=-\int u|\nabla(\log u-w)|^2-\varepsilon\int w_t^2
    -\varepsilon|\Omega|(\bar v')^2+\lambda\bar v'\\
 &=-\int u|\nabla(\log u-w)|^2-\varepsilon\int w_t^2\le0 .
\end{align*}
On a finite time interval the
difference of the two energies is bounded. On the other hand, if $w$ is given,
we choose a constant $c_0$ such that $w(\cdot,0)+c_0\ge0$ and put
$v=w+c_0+\lambda t/(\varepsilon|\Omega|)$. This function solves the original signal
equation and gives the same drift, and it stays nonnegative by the comparison principle.
The local estimates of Sections~\ref{sec:proof} and~\ref{sec:prelim} for
$\varepsilon>0$ also hold for $\varrho=0$ and therefore give Corollaries~\ref{cor:strict}--\ref{cor:global}
for $\varepsilon>0$, if we use $\mathcal H_0(u,w)$ in the assumption on the energy.
\newpar
For $\varepsilon=\varrho=0$, we consider the signal equation
$-\Delta w=u-\lambda/|\Omega|$, $\partial_\nu w=0$, $\int_\Omega w=0$ instead of the second equation of \eqref{eq:KS}.
The integral of the right-hand side is zero, and the additive constant is fixed by the prescribed mean value. We write $w=G_0u$ for its solution. For this equation the strict count and the global existence at the mass $4\pi$ are due to Ohtsuka, Senba and Suzuki \cite[Theorems~2 and~4]{OSS07}. The comparison argument used in \cite[Theorem~8.2]{CS26} gives in addition a lower bound on the whole domain for each finite time interval. Let us fix $t_0>0$ and put $b=\lambda/|\Omega|$ and
$z=e^{b(t-t_0)}u$. With $\Delta w=b-u$ we get
\[
 u_t-\Delta u+\nabla w\cdot\nabla u=u(u-b),\qquad
 z_t-\Delta z+\nabla w\cdot\nabla z=e^{b(t-t_0)}u^2\ge0 .
\]
On each $[t_0,t]$ with $t<T_{\max}$ the drift is smooth and
$\partial_\nu z=0$. Therefore we can apply the comparison principle for the Neumann problem to $z$ and the constant
subsolution $c_1=\min_{\Ob}u(\cdot,t_0)>0$. For $T_{\max}<\infty$ this gives us
\[
 u(x,t)\ge c_1e^{-b(t-t_0)}\ge c_1e^{-b(T_{\max}-t_0)}=:c>0 .
\]
If we test with nonnegative continuous functions, we get $\mu\ge c\dd x$
for every weak-$*$ limit $\mu$ of $u(t)\dd x$ as $t\uparrow T_{\max}$.
For this equation the decomposition of the limiting measure at a finite maximal
time is also known (see \cite[(14)]{OSS07} and
\cite[Section~8, (8.1)]{CS26}). It states that $\B$ is finite and that
\[
 \mu=\sum_{q\in\B}m(q)\delta_q+f\dd x,\qquad 0\le f\in L^1(\Omega),
\]
where $m(q)\ge8\pi$ for $q\in\Omega$ and $m(q)\ge4\pi$ for $q\in\partial\Omega$. (In \cite[(14)]{OSS07} even equality is stated. Here we only need the lower bounds.)
Outside of the finite set $\B$ the measure $\mu$ has the density $f$. Since $\B$
has Lebesgue measure zero, the inequality $\mu\ge c\dd x$ therefore gives
$f\ge c$ almost everywhere in $\Omega$. Thus we see that
$\sum_{q\in\B}m(q)=\lambda-\int f\le\lambda-c|\Omega|<\lambda$.
The same counting argument gives the orbit alternatives in
Corollary~\ref{cor:fourfold} and the critical global existence
conclusions of Corollary~\ref{cor:global}.
\newpar
On the unit disc with $\varrho=0$ there is exactly one nonconstant radial equilibrium for every mass $\lambda>8\pi$ which is sufficiently close to $8\pi$, and it concentrates at the center as $\lambda\downarrow8\pi$ \cite[Theorems~1.1 and~2.17]{MW26}. Its centered energy is larger than the energy of the constant state \cite[Proposition~10.4]{CV26}. Let us remark that in this limit the mass of the equilibria changes, whereas Corollary~\ref{cor:strict} is concerned with one solution at a finite blow-up time. The corollary does not exclude a concentration as $t\to\infty$ (compare \cite[Theorem~12.4]{CV26}).
\end{remark}

\begin{remark}
(a) In the radially symmetric solutions of Herrero and Vel\'azquez \cite{HV97} a mass $\Mi$ concentrates at the origin in finite time. Since these solutions can only blow up at the origin by Proposition~\ref{prop:NSS}(c), Theorem~\ref{thm:main} gives us a ball away from the origin in which a positive amount of mass remains. If we add both contributions, we see that $\lambda>\Mi$.
\newpar
(b) Of course one may ask whether the approach of the present paper extends to nonsmooth domains. For circular sectors of opening angle $\theta\in(0,\pi/2]$ Fuest and Lankeit \cite{FL23} showed that the critical mass in the full parabolic--parabolic system is $4\theta$. A lower bound for the mass at a corner blow-up point, as in Proposition~\ref{prop:NSS}(a), together with an extension of Theorem~\ref{thm:main} to corners would give global existence at $4\theta$. We do not pursue this question here.
\end{remark}

\section{Transfer to general coefficients}\label{sec:coefficients}
In this final section we show how all statements transfer to general diffusion, sensitivity, production and degradation coefficients. Let $U(x,s)$ and $V(x,s)$ be the cell density and signal in the original time variable $s$. Let us consider
\begin{equation}\label{eq:general-system}
 U_s=\nabla\cdot(D_1\nabla U-\chi U\nabla V),\qquad
 \tau V_s=D_2\Delta V-\gamma V+\alpha U
\end{equation}
with homogeneous Neumann conditions. Here $D_1,D_2>0$ are the cell and
signal diffusivities, $\chi,\alpha>0$ the sensitivity and production
coefficients, $\gamma\ge0$ the degradation rate, and $\tau\ge0$ the
relaxation parameter. For positive cell mass, in \eqref{eq:general-system} assume
$\gamma+\tau>0$. If both are zero, we use the separate mean-free parabolic--elliptic model
with $-D_2\Delta W=\alpha(U-M/|\Omega|)$, $\partial_\nu W=0$, $\bar W=0$,
where $M=\int_\Omega U$. In the cell equation $\nabla W$ is then the gradient of the signal. The change of variables
\[
 K=\frac{D_1D_2}{\chi\alpha},\qquad t=D_1s,\qquad
 U(x,s)=K u(x,t),\qquad V(x,s)=\frac{D_1}{\chi}v(x,t)
\]
gives the equations studied here with
\[
 \varepsilon=\frac{\tau D_1}{D_2},\qquad
 \varrho=\frac{\gamma}{D_2},\qquad M=\int_\Omega U=K\lambda .
\]
To see this we remark that the common factor on the right-hand side of the density equation is
$KD_1$. If we divide the signal equation by $D_1D_2/\chi$, we get
these coefficients for the relaxation and the degradation. The transformation
does not change the spatial coordinates, and thus all symmetries are preserved.
If $\psi\in C(\Ob)$, then $\int U(s)\psi=K\int u(D_1s)\psi$.
Letting $s\uparrow T_{\max}/D_1$ we see that the same identity holds for the
limiting measures. Thus the point masses and the regular density are multiplied by
the factor $K$.
\newpar
At a finite maximal time $s_{\max}=T_{\max}/D_1$, the limiting
measure for $U$ is $K$ times the limiting measure for $u$. A lower
bound $u\ge c$ on the cylinder in Theorem~\ref{thm:main} becomes
$U\ge Kc$ on the same spatial neighbourhood for
$s_{\max}-R^2/D_1<s<s_{\max}$. Multiplying the
strict mass count by $K>0$ and using $M=K\lambda$ gives
$8\pi K N_i+4\pi K N_b=K(8\pi N_i+4\pi N_b)<K\lambda=M$, with the energy hypothesis
of Corollary~\ref{cor:strict} when $\tau>0$. The count becomes
$2N_i+N_b\le\lceil M/(4\pi K)\rceil-1$. In the fourfold case the
interval is $16\pi K<M\le24\pi K$, and the center is the only
possible blow-up point at the lower endpoint. If blow-up occurs at four boundary points and $\tau=0$, $\gamma>0$, each point carries $4\pi K$ and the regular part has mass $M-16\pi K$. The critical masses in
Corollary~\ref{cor:global} are $4\pi K$ on a general smooth domain and
$8\pi K$ under the stated symmetries on the disc.
\newpar
With reference density $K$ the general free energy is
\[
 \mathsf H_\gamma(U,V)=D_1\int U\log(U/K)-\chi\int UV+
 \frac{\chi}{2\alpha}\int(D_2|\nabla V|^2+\gamma V^2)
 =D_1K\mathcal H_{\varrho}(u,v).
\]
In the entropy term $\log(U/K)=\log u$. The coupling has coefficient
$\chi K(D_1/\chi)=D_1K$, and the gradient term has coefficient
$(\chi D_2/\alpha)(D_1/\chi)^2=D_1K$. The remaining quadratic term
has the additional ratio $\gamma/D_2=\varrho$.
Thus a lower bound for one of the two energies also gives a lower bound
for the other one. For zero degradation and a centered signal,
the same formula uses $V-\bar V$ and $v-\bar v$. For the mean-free elliptic equation in Remark~\ref{rem:meanfree}, the transformed source is $\alpha(U-M/|\Omega|)$ and the same change of variables transfers the strict count and the critical global existence conclusions.

\section*{Statements and Declarations}
\paragraph{Funding.} The author received no funding for this work.
\paragraph{Competing interests.} The author declares no competing interests.
\paragraph{Data availability.} The results are analytical, and no datasets were generated or analysed. All proofs are contained in the article.
\paragraph{Use of generative AI\@.} The research problem was posed by the author. The main results, including their statements and proofs, were developed in a continuing dialogue between the author and the AI tools ChatGPT and Codex (OpenAI, GPT-6, GPT-6 Astra, GPT-6.2 Astra and GPT-6.3 Astra) and Claude (Anthropic, Claude Opus 5.5 and 5.6). The author chose the questions to be studied, proposed the main directions of the proofs, and decided which results were included in the paper. In particular, he proposed to start from the mass estimates of Nagai, Senba and Suzuki and to ask whether the whole mass can concentrate at the critical values. Furthermore, he named many known results from the literature which should be followed up. With these references to other papers and authors he also guided some steps of the proofs and strongly influenced the choice of the approach. The tools also contributed ideas of their own. They suggested statements and intermediate steps and worked out drafts of the proofs. The author examined these drafts, asked for further explanations where an argument was not clear, and identified gaps, which were then closed. The tools were also used to check arguments and the literature, to draft and revise the manuscript and the LaTeX sources, and for numerical checks of the growth rate discussed in the introduction. No proof depends on these numerical checks. Claude Opus 5.6 generated the TikZ code for Figures~\ref{fig:mass}--\ref{fig:harnack}. After the completion of the manuscript, Claude and ChatGPT were also used to check parts of the proofs with the proof assistant Lean 4. This check is only partial. It still assumes several cited theorems and analytic properties of the solutions, and it is not a complete formal verification of the paper. The author verified every step of the proofs and takes full responsibility for the statements, proofs, references and all other content.
\paragraph{ORCID\@.} \href{https://orcid.org/0000-0002-6249-171X}{0000-0002-6249-171X}.

\end{document}